\documentclass[11pt,letterpaper]{article}
\usepackage[margin=0.95in,top=0.92in,bottom=0.95in,footskip=28pt]{geometry}
\usepackage[T1]{fontenc}
\usepackage[utf8]{inputenc}
\usepackage{mathtools,amsthm}
\usepackage[tt=false,type1=true]{libertine}
\usepackage[varqu]{zi4}
\usepackage[libertine]{newtxmath}
\usepackage{microtype,booktabs,graphicx,xcolor,placeins,enumitem}
\usepackage{pgfplots}
\usepgfplotslibrary{groupplots,fillbetween}
\pgfplotsset{compat=1.18}
\usepackage[round,authoryear]{natbib}
\usepackage{xurl}
\usepackage{hyperref}
\definecolor{linkink}{RGB}{19,70,103}
\hypersetup{colorlinks=true,allcolors=linkink,pdfauthor={Vyacheslav Kungurtsev},pdftitle={Guarantees for Receding-Horizon Logical Planning Integrated with Model Predictive Control}}
\setlist{topsep=4pt,itemsep=3pt,parsep=0pt}
\usepackage[font=small,labelfont=bf]{caption}
\newcommand{\Description}[1]{\ignorespaces}
\newtheorem{theorem}{Theorem}[section]
\newtheorem{lemma}[theorem]{Lemma}
\newtheorem{corollary}[theorem]{Corollary}
\newcommand{\R}{\mathbb R}
\newcommand{\cS}{\mathcal S}
\newcommand{\cG}{\mathcal G}
\newcommand{\cA}{\mathcal A}
\newcommand{\norm}[1]{\left\lVert#1\right\rVert}
\newcommand{\abs}[1]{\left|#1\right|}
\newcommand{\eps}{\varepsilon}

\providecommand{\doi}[1]{\href{https://doi.org/#1}{\nolinkurl{doi:#1}}}
\title{\LARGE\bfseries Guarantees for Receding-Horizon Logical Planning\\[2pt]
Integrated with Model Predictive Control}
\author{Vyacheslav Kungurtsev\thanks{This document has been authored in part by UT-Battelle, LLC under Contract No. DE-AC05-00OR22725 with the U.S. Department of Energy. The United States Government retains and the publisher, by accepting the article for publication, acknowledges that the United States Government retains a non-exclusive, paid-up, irrevocable, world-wide license to publish or reproduce the published form of this manuscript, or allow others to do so, for United States Government purposes. The Department of Energy will provide public access to those results of federally sponsored research in accordance with the DOE Public Access Plan (\url{https://www.energy.gov/doe-public-access-plan}).}\\[3pt]
\small Oak Ridge National Laboratory, Oak Ridge, Tennessee, USA}
\date{}
\begin{document}
\maketitle
\begin{abstract}
\textbf{Background}\enspace A controller may reach every requested pose while the planner fails to finish the task. Even when the task succeeds, the cost of correcting an inaccurate motion can change which plan is preferable.
\textbf{Objectives}\enspace We ask when receding-horizon logical planning coupled to model predictive control (MPC) reaches a verified goal and how much more execution can cost than the best certified plan under the same action budget and execution rules.
\textbf{Methods}\enspace We use a fuzzy representation of the measured state and an estimate of the closed-loop sensitivity to correct the MPC parameters for a selected action. We bound the number of attempts while allowing each attempt to start where the preceding one ended. At each decision, the planner preserves a feasible continuation within a decreasing budget.
\textbf{Results}\enspace Under explicit conditions on correction, verification and planning time, the task finishes in finite time. We bound the excess cost in terms of action-cost errors, errors in the value of a continuation, and search error. A decision-error bound strictly below the smallest positive action-value gap guarantees a reference-optimal action. Across three deterministic simulation studies, the controller with correction completed all 1,237 missions, compared with 158 for MPC alone. In manufacturing, accounting for correction changed the preferred order in 45 of 121 settings.
\textbf{Conclusions}\enspace A planner can certify completion despite model mismatch. Reliable cost comparisons also require estimates of the effort spent correcting each action.
\end{abstract}

\section{Introduction}
Consider a robot that deposits two layers of alloy A and two of alloy B, then inspects the finished part. The order matters because each layer changes how the next affects the material. Suppose that both ABBA and BAAB pass inspection. The planner prefers ABBA on the basis of nominal travel and temperature changes. Yet in one of the simulations in Section~\ref{sec:examples}, ABBA requires 15 blocks of motion and BAAB requires only 11. Once we charge for every attempt to position the tool and reach the required temperature, BAAB costs less.

In earlier work, \citet{kungurtsev2026mission} proposed a two-level formulation for such tasks. A classical planner specifies an action and its intended effect. A world model translates the action into a model predictive control (MPC) problem, and fuzzy maps express the measured physical state in the planner's vocabulary. Two questions remain. When does feedback from an unsuccessful attempt suffice to complete the action? If individual actions can be completed, how much can a planner lose by repeatedly revising its plan?

We distinguish three sources of error. The dynamics used by MPC may predict motion inaccurately. The map from a logical action to its MPC parameters may request an unsuitable reference even with exact dynamics. Finally, the planner may misjudge the cost of executing the action. These errors call for different responses. Recomputing a control from a fresh measurement can reproduce the same endpoint error if the reference is biased. Correcting the reference can restore feasibility while leaving the ranking of plans inaccurate.

Our first result concerns a single action. We differentiate a discrepancy between the measured and intended logical states through the sequence of feedback controls computed by MPC. Each retry starts from the physical state left by the previous attempt, including any intervening motion. We bound the resulting change in the loss separately from the error in its derivative. Lemma~\ref{lem:interface} gives a finite bound on the number of attempts needed to pass a readiness test. Before the planner records a deposition, it must also verify that the robot deposited the material and that the resulting state permits the next action.

Our second result concerns replanning. A controller can reach every target it receives while the planner alternates between two targets indefinitely. We allow detours as long as a feasible continuation fits within a budget that decreases after each action. Theorem~\ref{thm:main} bounds the time to the first verified goal and compares the realized cost with the least cost among certified plans under the same budget and execution rules. Corollary~\ref{cor:asymptotic} gives separate conditions for convergence of the physical cost gap and for identifying reference-optimal actions after finitely many refinements. The results do not presume any particular rate of learning.

We allow first-order formulas over a fixed finite object domain. The guarantee requires each certified action to realize its specified logical effect from every admitted starting state. Constructing this action library and finding an initial feasible plan can themselves be difficult. Propositional planning already has considerable worst-case complexity \citep{bylander1994complexity}, and more general planning languages admit undecidable instances \citep{erol1995complexity}. As in real-time heuristic search \citep{bulitko2006learning}, the time available to choose an action matters. Our time bound includes deliberation and permits the planner to use a verified backup at its deadline.

Section~\ref{sec:problem} defines the planning problem, and Section~\ref{sec:interface} describes the feedback between planning and control. Sections~\ref{sec:certificates} and~\ref{sec:theory} give the execution and performance guarantees. Section~\ref{sec:examples} studies satellite pointing, manufacturing and laboratory automation. Section~\ref{sec:related} relates the analysis to earlier work. Section~\ref{sec:conclusions} concludes.

\section{Logical Planning under Model Mismatch}
\label{sec:problem}

The planner selects an action and predicts its logical effect. The controller tries to realize that effect, but the resulting physical state may have a different logical interpretation. We first formulate the problem allowing such discrepancies. We use $i$ to count logical decisions and $k$ to count physical samples. Section~\ref{sec:interface} introduces a third index $j$ for successive attempts to prepare the same action.

Throughout, $\mathbb N_0=\{0,1,\ldots\}$, $\R$ is the real line, and $|\cdot|$ denotes absolute value or the cardinality of a finite set. Unless a different norm is specified, we use the Euclidean vector norm and its induced matrix norm. We write $\mathbf1_{\{E\}}$ for the indicator of a condition $E$. For a differentiable map $F$, $D_vF$ denotes its Jacobian with respect to the argument $v$, with output coordinates indexing rows. The symbol $\bot$ denotes an unresolved or invalid logical observation.

\subsection{Objects, states, actions, and a logical goal}
\label{sec:logical-problem}

Fix a nonempty finite object domain $\mathcal O$ and finitely many predicate symbols of specified arities. Constants, equality, static predicates and static functions have fixed interpretations on $\mathcal O$. For each dynamic predicate of arity $r$, take one ground atom for each tuple in $\mathcal O^r$. Enumerate these atoms as $L_1,\ldots,L_P$. If two lists of arguments evaluate to the same tuple, they refer to the same atom of a given predicate. A valuation $s\in\mathcal V=\{0,1\}^P$ assigns a truth value to each dynamic atom, whether or not the assignment satisfies the task invariants.

We write $s\models\phi$ when the first-order formula $\phi$ holds under $s$ and the fixed static interpretations. Quantifiers range over $\mathcal O$. Formulas used as tests are closed after substitution of the action arguments. For subformulas with free variables, the variable assignment is understood. We allow arbitrary nesting of quantifiers and negations. Even nested function terms take values in the same finite domain.

Let $\phi_{\rm inv}$ be the formula of task invariants, and $\phi_G$ the goal formula. The admissible logical states and goal states are
\begin{equation}\label{eq:logical-state-sets}
 \cS=\{s\in\mathcal V:s\models\phi_{\rm inv}\},
 \qquad \cG=\{s\in\cS:s\models\phi_G\}.
\end{equation}
Required ordering can be represented by a finite monitor whose memory variables are included among the atoms. For example, a recorded inspection flag distinguishes an inspected part from an otherwise identical uninspected part. The monitor updates the flag when it verifies the inspection event. Position alone cannot establish whether inspection took place.

An action schema gives a parameterized action, its precondition and a description of its effects. We instantiate finitely many such schemas over $\mathcal O$ and distinguish finitely many implementation choices for each instance. A member $a$ of the resulting finite set $\cA$ specifies both a ground action and its implementation, also called a primitive. Its first-order precondition is $\operatorname{Pre}_a$. At planning boundary $i\in\mathbb N_0$, the current model supplies a partial deterministic successor map
\[
 \widehat T_i:\cS\times\cA\rightharpoonup\mathcal V.
\]
The model can specify the successor by add, delete and conditional effects or use a learned predictor. It admits an action at $s$ only if $s\models\operatorname{Pre}_a$, the successor is defined and $\widehat T_i(s,a)\in\cS$. A frame condition specifies which atoms retain their values. Realizing the modeled transition requires establishing both the effects and the frame conditions. A nominal plan of length $L\in\mathbb N_0$ from $s$ consists of actions $\bar a_0,\ldots,\bar a_{L-1}$ and states $\bar s_0,\ldots,\bar s_L$ satisfying
\begin{equation}\label{eq:nominal-plan}
 \bar s_0=s,\qquad
 \bar s_j\models\operatorname{Pre}_{\bar a_j},\qquad
 \bar s_{j+1}=\widehat T_i(\bar s_j,\bar a_j)\in\cS,
 \qquad \bar s_L\in\cG.
\end{equation}
The transition conditions apply for $0\leq j<L$. We stop at the first goal, so $\bar s_j\notin\cG$ for $j<L$ and $L=0$ is possible precisely at a goal. The model index $i$ remains fixed throughout this search.

\subsection{Physical execution, observations, and actual cost}
\label{sec:physical-problem}

Let $\mathcal X\subseteq\mathbb R^{n_x}\times\mathcal Q$ be the augmented physical state space. Here $n_x$ is the number of continuous coordinates, and the finite set $\mathcal Q$ contains monitored modes and the task memory just described. Let $\mathcal U\subseteq\mathbb R^{n_u}$ be the control-input set, with $n_u$ input coordinates. The fast sampling index is $k\in\mathbb N_0$, with sample period $\Delta t>0$. The real system evolves according to
\begin{equation}\label{eq:true-system}
 x_{k+1}=f_k^\star(x_k,u_k,w_k),\qquad x_0\in\mathcal X,
\end{equation}
where $f_k^\star:\mathcal X\times\mathcal U\times\mathcal W\to\mathcal X$ is the physical transition map, $u_k\in\mathcal U$ is the applied input and $w_k\in\mathcal W$ is an external input. At this stage we impose no probability law or magnitude bound on $w_k$ and no bound on prediction error. A causal choice of $w_k$ can represent an environment that responds to the history. Safety requires that the actual state and input remain in specified admissible sets $\mathcal X_{\rm safe}\subseteq\mathcal X$ and $\mathcal U_{\rm safe}(x)\subseteq\mathcal U$. If the application requires continuous-time safety, this condition also applies between samples.

The true grounding map $\operatorname{val}:\mathcal X\to\mathcal V$ assigns logical truth values to the physical state and monitored memory. For example, it may test the position of a tool against a prescribed tolerance and read a flag recording the last operation. Write $\widehat x_k\in\mathcal X$ for the measured state. Our principal setting uses exact measurements,
\begin{equation}\label{eq:exact-sensors}
 \widehat x_k=x_k.
\end{equation}
With this assumption we can isolate the effect of an inaccurate planning model or prediction dynamics. The controller still has to translate this numerical measurement into a logical observation. Write $\widehat s_i\in\cS\cup\{\bot\}$ for the result of that translation at boundary $i$, and $s_i=\operatorname{val}(x_{k_i})$ for the true valuation, where $k_i$ is the fast sample at that boundary and $k_0=0$. Even with exact numerical measurements, an inaccurate grounding rule can give $\widehat s_i\ne s_i$, or a test may be unresolved. A true valuation outside $\cS$ at a planning boundary constitutes a task failure. A bounded observation-error extension is introduced only with the certificates below.

A \emph{physical implementation} of action $a$ is a causal control procedure with internal memory and a stopping test. Given the measured starting state, the action and its intended successor, it supplies inputs until the test accepts or the procedure declares failure. One implementation may contain many fast MPC updates and several parameter-correction blocks. It may also include a discrete commit, such as capturing an image or depositing material, once measurements establish readiness. The completed execution and its event record determine the actual successor.

An instantaneous event may apply a reset $x(k^+)=R_a(x(k^-))$ to the task memory and process variables, where $-$ and $+$ indicate the states immediately before and after the event. At each sample,~\eqref{eq:true-system} maps the state after all resets to the state before any resets at the next sample. A planning boundary uses the state after the preceding action. If several boundaries share a sample, their logical indices order the resets, and $x_{k_i}$ denotes the state at the particular boundary $i$. A purely discrete action can therefore have $k_{i+1}=k_i$ and still incur an event charge and consume one logical action.

Let $\mathfrak h_i$ denote the history available at boundary $i$. It comprises past and current measurements, past actions and controls, verified events, costs and internal model parameters. Write $C_i\geq0$ for the realized cost of decision $i$ and its execution, including all corrective control, confirmation, and charged deliberation or waiting. For example, a cost additive over samples takes the form
\[
 C_i=\sum_{k=k_i}^{k_{i+1}-1}\ell_k^\star(x_k,u_k,w_k)+c_i^{\rm ext},
\]
where $\ell_k^\star\geq0$ is the per-sample cost evaluated at the state used for the control step and $c_i^{\rm ext}\geq0$ collects event charges or external costs not already counted. More generally, $C_i$ may be a nonnegative functional of the execution up to the next boundary. Let $g^\star:\mathcal X\to[0,\infty)$ be a terminal charge and $\rho:\mathbb N_0\to[0,\infty)$ a nondecreasing action-count penalty with $\rho(0)=0$. A successful mission ending after $M$ actions has objective
\begin{equation}\label{eq:real-mission-objective}
 J_{\rm phys}=\sum_{i=0}^{M-1}C_i+g^\star(x_{k_M})+\rho(M),
 \qquad s_M\in\cG.
\end{equation}
The mission stops at its first verified goal at a planning boundary. Merely predicting a goal or transiently passing through a goal configuration during an action does not end the mission. To permit further useful activity before completion, one can include an explicit completion flag in $\phi_G$, as in the satellite example below. We assign $J_{\rm phys}=+\infty$ to an unsuccessful run, including a safety violation or a false declaration of success. We record the cost incurred before failure separately.

\subsection{Imperfect models and the real-time planning objective}
\label{sec:arbitrary-mismatch}

The planner maintains estimated action costs $\widehat c_i:\cS\times\cA\to\mathbb R$ and terminal charges $\widehat g_i:\cG\to\mathbb R$, together with $\widehat T_i$. These estimates may depend on $\mathfrak h_i$. We distinguish three sources of mismatch, all unrestricted at this stage.
\begin{enumerate}
 \item The dynamics used to predict the next physical state can disagree with the plant~\eqref{eq:true-system} at the same measured state and control.
 \item Even with exact dynamics, the map from a logical action to its MPC parameters can supply an unsuitable reference, constraint or objective.
 \item The planner's estimated cost can differ from the cost of the entire stopped execution, including any corrections and terminal charges.
\end{enumerate}
A wrong or unresolved logical successor is one possible outcome of execution. In the general problem the symbolic predictor itself may also be wrong. The guarantees below fix the verified effects and allow numerical discrepancies within explicit bounds.

An online policy uses $\mathfrak h_i$ to select the next action and updates its decisions as new measurements become available. We call the policy \emph{real-time} when a prescribed finite deadline at each decision bounds the time until it issues an action or invokes a specified fallback. A deadline includes time spent checking applicability and, when needed, selecting a backup. A deadline alone allows failure. For successful real-time operation the policy must issue an executable action within it. Its task is to preserve safety, reach a verified state in $\cG$ in finite physical time, and minimize~\eqref{eq:real-mission-objective} within the declared implementation class. The objective is evaluated pathwise in a fixed environment. Later performance comparisons fix the same initial physical state, environment, implementation rules, and initialization for both the computed policy and its comparator.

With arbitrary mismatch an environment may prevent every motion toward the goal. Even in a fixed environment, the available implementations may fail to realize any useful transition. Section~\ref{sec:certificates} specifies conditions under which actions are executable.

\subsection{Receding-horizon replanning}
\label{sec:general-replanning}

At boundary $i$, freeze the current learned models and choose an integer symbolic horizon $H_i\geq1$, measured in logical actions. For a decoded non-goal state $\widehat s_i$, a candidate continuation has length $1\leq\ell\leq H_i$, starts at $\bar s_{0|i}=\widehat s_i$, and follows the modeled transitions and preconditions in~\eqref{eq:nominal-plan}. It ends at the first modeled goal or at depth $H_i$, whichever comes first. Denote the predicted states and proposed actions by $\bar s_{j|i}$ and $\bar a_{j|i}$.

Let $\widehat U_i(s,n)$ estimate the remaining objective from logical state $s$ after $n$ actions. For $g\in\cG$, set $\widehat U_i(g,n)=\widehat g_i(g)$. At a non-goal it includes the estimated future action costs, terminal charge and additional length penalty beyond $n$. The finite search seeks to minimize
\begin{equation}\label{eq:general-rh-objective}
 \sum_{j=0}^{\ell-1}\widehat c_i(\bar s_{j|i},\bar a_{j|i})
 +\rho(i+\ell)-\rho(i)
 +\widehat U_i(\bar s_{\ell|i},i+\ell).
\end{equation}
For complete-plan replanning, restrict candidates to plans that reach a goal within a declared finite action bound. The terminal term then reduces to $\widehat g_i$. At shorter horizons, even an exact solution of the finite search can leave an error in the continuation estimate.

We repeat the following steps until the task succeeds or a failure is declared.
\begin{enumerate}
 \item Read the physical state and event memory and form $\widehat s_i$. If the observation is unresolved or contradicts the complete goal test, invoke a specified safe recovery procedure or report failure. Stop successfully when the observation and test agree that the goal has been reached.
 \item Seek a continuation from $\widehat s_i$ that satisfies the model. Allow time to invoke a verified backup or report failure if the search cannot return a continuation by the deadline. During deliberation a holding controller must maintain the physical state within the required limits. Its samples and charges count toward the elapsed time and cost of this decision. Holding consumes no logical action.
 \item Refresh the measurement after deliberation and recheck applicability. If the decoded state has changed, repeat the checks and search with the new observation under the same deadline. Execute only the first action $a_i=\bar a_{0|i}$ of a still-applicable continuation, retaining $s_i^d=\widehat T_i(\widehat s_i,a_i)$ as its intended successor and using fresh sensor feedback. The remaining proposed actions provide lookahead and can change at the next boundary.
 \item Measure the endpoint and cost, verify any discrete event and logical effects, update the learned models, and replan from the new observation. Record any discrepancy between the predicted and observed outcomes.
\end{enumerate}
Replanning from observations permits recovery from an unexpected logical state, but neither a finite lookahead nor repeated model updates prevents indefinite cycling by itself. We next specify how to correct the physical implementation while holding the selected logical action fixed.
\section{World Models, Fuzzy State Feedback, and Action-Triggered MPC}
\label{sec:interface}\label{sec:architecture}

The controller and the planner use observations at different times.
After a block of MPC steps, the controller can adjust its parameters
while retaining the intended logical successor. After the action ends,
the planner uses the observations and event record to choose its next
action. We specialize the two-level formulation of
\citet[Secs.~6.1--6.6]{kungurtsev2026mission} by specifying a
normalized mixture of logical states and a loss on its marginals.

\subsection{The world model and the selected action}
\label{sec:world-model}

Fix an enumeration of the finite valuation space $\mathcal V$, let
$n_{\mathcal V}=|\mathcal V|$, and write
\[
 \Delta(\mathcal V)=\{q\in\R^{n_{\mathcal V}}:q_\sigma\geq0
 \text{ for every }\sigma\in\mathcal V,\quad
 \textstyle\sum_{\sigma\in\mathcal V}q_\sigma=1\}.
\]
The world model consists of a transition predictor
$P_\eta:\cS\times\cA\to\Delta(\mathcal V)$, a planning stage-cost
model $c_\xi:\cS\times\cA\to\R$, a terminal-cost model
$g_{\xi_T}:\cG\to\R$, and an action-to-MPC map $W_\psi$.
The parameter vectors $\eta$, $\xi$, $\xi_T$, and $\psi$ belong to
specified finite-dimensional Euclidean parameter spaces. The notation
$P_\eta(\sigma\mid s,a)$ denotes the component indexed by $\sigma$.
It is a model score and imposes no stochastic assumption on the true
environment. At logical boundary $i$, the current planning estimates are
$\widehat c_i=c_{\xi_i}$ and $\widehat g_i=g_{\xi_{T,i}}$.
One way to obtain $\widehat T_i(s,a)$ is to maximize
$P_{\eta_i}(\sigma\mid s,a)$ over the successors permitted by the
action description, using a fixed rule to resolve ties. If the
precondition fails or no successor is permitted, the prediction is
undefined. Section~\ref{sec:certified-graph} fixes the successors
used in the guarantees.

Consider one selected action $a$ from the decoded planning state
$s=\widehat s_i\in\cS$ and
write $s^d=\widehat T_i(s,a)$ for its intended successor. This choice is
held fixed while that action is corrected.
For a measured physical state $\widehat x$, the map
\[
 W_\psi(\widehat x,s,a,s^d)\in\Theta\subseteq\R^{n_\theta},
 \qquad \psi\in\Psi\subseteq\R^{n_\psi},
\]
constructs the numerical MPC parameters. Here $n_\theta$ and $n_\psi$
are their dimensions and $\Theta$ and $\Psi$ are their permitted sets.
We suppress the dependence on task information and feedback history.
For an action requiring continuous preparation, let $j\geq0$ count
correction blocks, let $\widehat x_j$ be the observation at the start
of block $j$, and let $\psi_j$ be the current correction parameter.
The superscript $F$ marks the tuple produced using feedback correction.
The output is
\begin{equation}\label{eq:theta}
 \theta_j^F=W_{\psi_j}(\widehat x_j,s,a,s^d),
 \qquad \theta=(p^w,p^g,p^f,p^h,p^a).
\end{equation}
The five blocks have dimensions
$n_w,n_g,n_f,n_h,n_a$, respectively, with
$n_\theta=n_w+n_g+n_f+n_h+n_a$. They parameterize the terminal cost,
running cost, prediction dynamics, constraints, and admissible inputs,
as in the original action-triggered MPC construction
\citep[Sec.~6.3]{kungurtsev2026mission}. In the additive case,
$W_\psi=W_{\rm raw}+\psi$, the correction has dimension $n_\theta$.
The proposal $W_{\rm raw}$ is fixed when differentiating with respect
to $\psi$ but can change with the next observation. A lower-dimensional
correction can, for example, change a tracking reference shared by the
running and terminal costs.

\subsection{The MPC problem and its physical execution}
\label{sec:mpc-implementation}

For a physical state $x$, let $x^c\in\R^{n_x}$ denote its continuous
component. We retain its monitored mode and task memory in the action
context. For each solve choose an integer prediction horizon
$N_{\rm mpc}\geq1$. The terminal-cost
function $\ell_f:\R^{n_x}\times\R^{n_w}\to\R$, running-cost function
$\ell_{\rm mpc}:\R^{n_x}\times\R^{n_u}\times\R^{n_g}\to\R$, and
prediction map
$f_{\rm mpc}:\R^{n_x}\times\R^{n_u}\times\R^{n_f}\to\R^{n_x}$
are specified by the implementation. Let
$h_{\rm mpc}:\R^{n_x}\times\R^{n_u}\times\R^{n_h}\to\R^{n_c}$
collect its $n_c$ state-input inequalities. Let
$b_{\rm mpc}:\R^{n_u}\times\R^{n_a}\to\R^{n_b}$ collect $n_b$
input inequalities, defining
$\widetilde U(p^a)=\{u\in\R^{n_u}:b_{\rm mpc}(u;p^a)\leq0\}$.
Only parameterizations with $\widetilde U(p^a)\subseteq\mathcal U$
are executable by the declared actuator interface. This requirement
does not establish the stricter state-dependent safety conditions.
Vector inequalities are componentwise. Modes and task-specific constants
are fixed context arguments in these functions. The parameterized
optimization uses predicted states $z_k\in\R^{n_x}$ and controls $v_k\in\R^{n_u}$. At a sensor observation $\widehat x$ it is
\begin{subequations}\label{eq:nominal-mpc}
\begin{align}
 \min_{z_0,\ldots,z_{N_{\rm mpc}},\,v_0,\ldots,v_{N_{\rm mpc}-1}}
 &\quad \ell_f(z_{N_{\rm mpc}};p^w)
       +\sum_{k=0}^{N_{\rm mpc}-1}
          \ell_{\rm mpc}(z_k,v_k;p^g),\\
 \text{subject to}&\quad z_0=\widehat x^c,\qquad
 z_{k+1}=f_{\rm mpc}(z_k,v_k;p^f),\\
 &\quad h_{\rm mpc}(z_k,v_k;p^h)\leq0,\qquad
 v_k\in\widetilde U(p^a),\qquad 0\leq k<N_{\rm mpc}.
\end{align}
\end{subequations}
The controller uses a prescribed rule to select a local solution
of~\eqref{eq:nominal-mpc}. Its first control defines
$\pi_\theta(\widehat x)=v_0^\star$. At the next physical sample it
observes the state, solves~\eqref{eq:nominal-mpc} again, and applies
only the newly computed first control. The horizon may shrink with the
remaining action time, as in \citet[Sec.~6.3]{kungurtsev2026mission}.
The examples use a fixed horizon. This prescribed schedule is an implicit
policy argument held fixed when differentiating. In either case the lower
MPC horizon $N_{\rm mpc}$ is distinct from the symbolic planning horizon $H_i$.

To define correction within one action, choose an integer block length
$m_a\geq1$ in physical samples. The integer $j\geq0$ counts successive
correction blocks, $k_j^{\rm start}$ is the absolute sample at which
block $j$ starts, and $x_{j,k}$ is its physical state after $k$ samples,
with $x_j=x_{j,0}$. Write $\widehat x_{j,k}$ for its measurement,
so $\widehat x_{j,0}=\widehat x_j$. The first block starts at or after
the logical boundary $k_i$, and successive starts satisfy
$k_{j+1}^{\rm start}\geq k_j^{\rm start}+m_a$. Any intervening
holding is part of the action's elapsed time and cost. The parameters
$\theta_j^F$ in~\eqref{eq:theta}
are held fixed during the block. The controller solves the MPC problem
at each new observation. The resulting trajectory satisfies
\[
 u_{j,k}=\pi_{\theta_j^F}(\widehat x_{j,k}),\qquad
 x_{j,k+1}=f_{k_j^{\rm start}+k}^{\star}
             (x_{j,k},u_{j,k},w_{k_j^{\rm start}+k}),
 \qquad 0\leq k<m_a.
\]
The disturbance sequence $w_k$ and the true plant $f_k^\star$ are
those of Section~\ref{sec:problem}. The block ends at
$y_j=x_{j,m_a}$, whose sensor measurement is $\widehat y_j$.
Let $E_j(x_j,\theta)$ denote the physical endpoint that this
feedback law would produce with parameters $\theta$. We fix the
start time, prior history, initial controller memory, observation
and environmental laws, and the exogenous inputs to those laws.
The controller and the environment can still react to a changed
trajectory within the block. The executed block gives
$y_j=E_j(x_j,\theta_j^F)$. Here and below the starting state $x_j$ is
local to the selected action, whereas $x_{k_i}$ refers to a planning boundary.

\subsection{From the measured physical endpoint to a mixture of states}
\label{sec:fuzzy-mixture}

For each of the grounded fluent atoms $L_1,\ldots,L_P$, specify a
membership function $\mu_\ell:\mathcal X\to[0,1]$. Its value represents the
degree to which the physical state supports $L_\ell$.  Define the vector
$\mu(x)=(\mu_1(x),\ldots,\mu_P(x))\in[0,1]^P$.
For every complete valuation $\sigma\in\mathcal V$, let
$T^\sigma:[0,1]^P\times\cS\times\cA\to[0,1]$ be a state-activation
map. The context $(s,a)$ permits action-specific aggregation, but the
output contains all valuations, including those that violate a task
invariant. One concrete choice is the product of its positive and
negative literal memberships,
\begin{equation}\label{eq:state-activation}
 T^\sigma(v;s,a)=
 \prod_{\ell:\,\sigma\models L_\ell}v_\ell
 \prod_{\ell:\,\sigma\not\models L_\ell}(1-v_\ell),
 \qquad v\in[0,1]^P.
\end{equation}
An empty product equals one. This choice has total activation one when
summed over all valuations, since this sum factors as
$\prod_{\ell=1}^P(v_\ell+1-v_\ell)=1$. Other aggregations can require
normalization.

Let $\mathcal T(v;s,a)=(T^\sigma(v;s,a))_{\sigma\in\mathcal V}$ and
$Z(v;s,a)=\sum_{\sigma\in\mathcal V}T^\sigma(v;s,a)$.
For a nonnegative vector $t$ with positive sum, define
$\mathcal N(t)=t/(\mathbf1^\top t)$, where $\mathbf1$ is the
all-ones vector of dimension $n_{\mathcal V}$. Wherever $Z>0$, the
complete fuzzy-state map is
\begin{equation}\label{eq:state-mixture}
 Q_{s,a}(x)=\mathcal N(\mathcal T(\mu(x);s,a))
       \in\Delta(\mathcal V),\qquad
 \widehat q_j=Q_{s,a}(\widehat y_j).
\end{equation}
The maps are required to have $Z$ bounded away from zero on a region
where their sensitivities are used. Under~\eqref{eq:state-activation},
$Z=1$ identically. An alternative aggregation that gives $Z=0$ at a
measurement provides no mixture or gradient update there. The
observation is unresolved and requires recovery or failure handling.
The weights in $\widehat q_j$ express degrees of membership.
Section~\ref{sec:certificates} gives a separate rule for certifying a
logical valuation from the measurements and event record.

An action may require feedback on only a few predicates. To extract
the relevant marginals, choose a fixed matrix
$\mathsf M_a\in\{0,1\}^{r_a\times n_{\mathcal V}}$, where $r_a$
is the number of retained categories. Its rows are indicators of
specified classes of valuations. If the rows are grouped into
partitions of $\mathcal V$, then each column contains exactly one
entry equal to one per group, and $\mathsf M_a q$ concatenates the
corresponding marginals. The choice $\mathsf M_a=I_{n_{\mathcal V}}$
retains the entire mixture, where $I_d$ denotes the $d\times d$ identity.
A factored representation may permit direct computation of the
marginals without enumerating all valuations.
For the fixed current context, abbreviate
\[
 \mathcal X_{s,a}^{+}=\{x\in\mathcal X:Z(\mu(x);s,a)>0\},
 \qquad \Phi_a=\mathsf M_a Q_{s,a}:\mathcal X_{s,a}^{+}\to\R^{r_a}.
\]
For each $\sigma\in\mathcal V$, let $e_\sigma\in\R^{n_{\mathcal V}}$
be the canonical basis vector with its only nonzero entry at $\sigma$. Define the discrepancy and its scalar loss by
\begin{equation}\label{eq:fuzzy-loss}
\begin{split}
 r_j(\psi)&=\mathsf M_a\left[
  Q_{s,a}\!\left(E_j(x_j,W_\psi(\widehat x_j,s,a,s^d))\right)
                         -e_{s^d}\right],\\
 \mathcal L_j(\psi)&=\tfrac12\norm{r_j(\psi)}^2,
 \qquad \widehat r_j=\mathsf M_a(\widehat q_j-e_{s^d}).
\end{split}
\end{equation}
The target $\mathsf M_a e_{s^d}$ is fixed by the chosen successor.
The residual $r_j(\psi)$ describes a hypothetical execution from the
current start. The measured residual $\widehat r_j$ is available only
after executing the block at $\psi_j$. We fix all memberships and
aggregation rules for this action and require all endpoints used in
the loss and its derivatives to lie in $\mathcal X_{s,a}^{+}$.

A marginal can describe readiness for a discrete event, such as being
correctly positioned before image acquisition or material deposition.
An exact event flag in the full mixture still records that the event
is pending. In this case $\mathsf M_a$ selects the preparation predicates
and omits the event flags, so
$\mathsf M_a e_{s^d}$ specifies the required preparation values.
Completion of the whole action additionally requires the separately
observed discrete event and all remaining effects.

\subsection{Differentiating the fuzzy discrepancy through the controller}
\label{sec:fuzzy-differentiation}

Derivatives with respect to physical state refer to its continuous
coordinates on a regular mode branch. Monitored discrete modes are
checked separately. If a block crosses a mode transition, it must be
split into regular blocks or its endpoint sensitivity must include the
transition's appropriate derivative. Fix the current start state,
observation, action, intended successor, and history while
differentiating. Let
$S_j=D_\theta E_j(x_j,\theta_j^F)\in\R^{n_x\times n_\theta}$
be the continuous endpoint sensitivity and
$J_j=D_\psi r_j(\psi_j)\in\R^{r_a\times n_\psi}$ the discrepancy
Jacobian. On a differentiable branch the full composition gives
\begin{equation}\label{eq:sensitivity-chain}
\begin{split}
 J_j={}&\mathsf M_a\,
 D\mathcal N\bigl(\mathcal T(\mu(y_j);s,a)\bigr)\,
 D_v\mathcal T(\mu(y_j);s,a)\,D_x\mu(y_j)\,
 S_j\,D_\psi W_{\psi_j}(\widehat x_j,s,a,s^d),\\
 \nabla\mathcal L_j(\psi_j)={}&J_j^\top r_j(\psi_j).
\end{split}
\end{equation}
With $q=\mathcal N(t)$ and $Z_t=\mathbf1^\top t$, the derivative of
normalization (extended to the open half-space $Z_t>0$) is
$D\mathcal N(t)=(I_{n_{\mathcal V}}-q\mathbf1^\top)/Z_t$.
The logical decision and the symbolic search remain fixed throughout
this calculation.

We obtain the derivatives of the MPC policy from the optimality
conditions. Let $\upsilon$ collect the primal
variables $(z_0,\ldots,z_{N_{\rm mpc}},v_0,\ldots,v_{N_{\rm mpc}-1})$
of~\eqref{eq:nominal-mpc}. Let $F(\upsilon,\theta)$ denote its
objective, $A(\upsilon,\widehat x^c,\theta)=0$ its equality
constraints, and $B(\upsilon,\theta)\leq0$ all its inequalities,
including the input inequalities. For the selected local solution, let
$\mathcal I$ be the active inequality indices, and let $\lambda$ and
$\nu\geq0$ be the equality and active-inequality multipliers,
respectively. The
Lagrangian and the active-branch Karush--Kuhn--Tucker (KKT) map are
\[
\begin{split}
 \mathfrak L(\upsilon,\lambda,\nu;\widehat x^c,\theta)
   &=F(\upsilon,\theta)+\lambda^\top A(\upsilon,\widehat x^c,\theta)
                           +\nu^\top B_{\mathcal I}(\upsilon,\theta),\\
 \mathcal K(\zeta,\widehat x^c,\theta)
   &=\bigl(\nabla_\upsilon\mathfrak L,\ A,\ B_{\mathcal I}\bigr)=0,
 \qquad \zeta=(\upsilon,\lambda,\nu).
\end{split}
\]
Here $B_{\mathcal I}$ is the subvector with indices in $\mathcal I$.
Write $\zeta^\star$ for the selected primal-dual solution, and use
subscripts on $\mathcal K$ for its partial Jacobians, for example
$\mathcal K_\zeta=D_\zeta\mathcal K$.
If the problem functions are twice continuously differentiable, the
selected branch has a nonsingular $\mathcal K_\zeta$, and its active
set persists locally, the implicit function theorem gives
\begin{equation}\label{eq:mpc-kkt-sensitivity}
 D_\theta\zeta^\star=-\mathcal K_\zeta^{-1}\mathcal K_\theta,
 \qquad
 D_{\widehat x^c}\zeta^\star=-\mathcal K_\zeta^{-1}\mathcal K_{\widehat x^c}.
\end{equation}
These derivatives describe the implemented policy when the solver
continues the same local solution. Linear independence of the active
constraint gradients, second-order
sufficiency, and strict complementarity are familiar sufficient local
conditions. Uniform estimates additionally require uniform
conditioning on the region in question
\citep{fiacco1976sensitivity,amos2018differentiable}.
Let $R_u$ be the fixed matrix selecting $v_0$ from $\zeta$.
Then $\pi_\theta=R_u\zeta^\star$, and applying $R_u$ to the two
sensitivities in~\eqref{eq:mpc-kkt-sensitivity} gives the policy
derivatives $D_\theta\pi_\theta$ and $D_{\widehat x^c}\pi_\theta$.

If the implementation takes a single real-time iteration, the computed
move can still depend on the previous optimizer iterate.
\citet[Sec.~4.2]{zanon2020rti} derive the corresponding sensitivities
for nonlinear MPC. In that case the iterate belongs to the controller
state and the derivative must follow its update. Using the converged
solution derivative in its place introduces an approximation error.

We propagate the policy derivatives through the successive
closed-loop updates. For the displayed recursion, suppose the
exogenous forcing within a block is independent of the state and input
perturbations being differentiated. With exact state observations, let
$S_{j,k}=D_\theta x_{j,k}^c$ for a fixed block start, so
$S_{j,0}=0$. Denote by $F^x_{j,k}$ and $F^u_{j,k}$ the partial
derivatives of the true continuous plant update with respect to its
state and control, evaluated along the executed trajectory with the
exogenous realization fixed. Similarly, let $\Pi^x_{j,k}$ and
$\Pi^\theta_{j,k}$ denote $D_{\widehat x^c}\pi_\theta$ and
$D_\theta\pi_\theta$, respectively, at the measurement and parameter
used at that sample. For a policy with no additional evolving memory,
the endpoint sensitivity is obtained from
\begin{equation}\label{eq:rollout-sensitivity}
 S_{j,k+1}=(F^x_{j,k}+F^u_{j,k}\Pi^x_{j,k})S_{j,k}
                      +F^u_{j,k}\Pi^\theta_{j,k},
 \quad S_{j,0}=0,\qquad S_j=S_{j,m_a}.
\end{equation}
Indeed, the control derivative at sample $k$ is
$\Pi^x_{j,k}S_{j,k}+\Pi^\theta_{j,k}$. Substitution in the plant
derivative gives~\eqref{eq:rollout-sensitivity}.
The term $F^u_{j,k}\Pi^x_{j,k}S_{j,k}$ accounts for subsequent
MPC optimizations starting from changed states. A derivative of the
terminal prediction in one optimization does not include this term.
This recursion assumes that the controller parameters affect the
plant only through the control input. In particular, changing the MPC
prediction parameter $p^f$ leaves the plant law fixed.
For a responsive environment, its causal dynamics must also be
differentiated or included in an augmented state. The general
$S_j=D_\theta E_j$ contains that dependence. Freezing responsive
disturbance values would omit it. Any such omitted dependence belongs
to the sensitivity approximation error. Likewise, for a differentiable
observation law the derivative of the measured state must replace
the state derivative in the policy calculation.

The actual $S_j$ is generally unknown. Following the closed-loop
sensitivity construction in \citet[Sec.~6.6.1]{kungurtsev2026mission},
a differentiable simulation or identification model supplies an
approximation $\widehat S_j$. Its parameters representing the physical
plant are held fixed when the controller parameters are varied.
We evaluate the fuzzy maps and their derivatives in~\eqref{eq:sensitivity-chain} at the measured endpoint $\widehat y_j$.
Combining these with
$\widehat S_j$ and the derivative of $W_\psi$ yields
$\widehat J_j$. Thus the discrepancy comes from the endpoint
measurement, while the counterfactual derivative is estimated.
An observation alone provides no derivative of the unobserved response
to a different controller. Any identification, solver, observation, or
differentiation error must be included in the Jacobian error bound used
in Section~\ref{sec:certificates}.

The fuzzy factors may be piecewise smooth, as with the saturated
memberships of the original implementation. The displayed chain rule
applies on each smooth branch. At a joining point, the correction uses
an actual derivative of the composite scalar loss when it exists. A
branch Jacobian $J_j$ gives the exact gradient only if
$J_j^\top r_j(\psi_j)=\nabla\mathcal L_j(\psi_j)$. For example, a piecewise
linear mixture can produce a smooth quadratic loss with zero gradient
at its central category. No smoothness or descent claim is inferred
at an arbitrary nonsmooth point.

\subsection{Updating the world model and replanning}
\label{sec:model-updates}

When preparation fails its readiness test and another block is
permitted, we use a step size $\alpha_a>0$ and set
\begin{equation}\label{eq:feedback-update}
 \psi_{j+1}=\psi_j-\alpha_a\widehat J_j^\top\widehat r_j,
 \qquad
 \theta_{j+1}^F=W_{\psi_{j+1}}(\widehat x_{j+1},s,a,s^d).
\end{equation}
The next block starts at $x_{j+1}=y_j$ if the blocks are consecutive.
Otherwise $x_{j+1}$ includes the effect of any intervening hold.
In either case, $\mathcal L_{j+1}(\psi_{j+1})$ can differ from
$\mathcal L_j(\psi_{j+1})$, the loss that the same update would have
produced at the old start. Section~\ref{sec:correction-bounds} bounds
this change. For the additive world-model
correction, $D_\psi W_\psi=I_{n_\theta}$. A general model retains the
last factor in~\eqref{eq:sensitivity-chain}.

The transition and cost models can also be updated from observations, as
in \citet[Sec.~6.5]{kungurtsev2026mission}. To make their roles
explicit, let $\widehat q$ be a recorded endpoint mixture and
$\widehat C$ the recorded cost of the corresponding completed action,
expressed in the same units and sign convention as $c_\xi$.
Illustrative differentiable training losses for that fixed record are
\[
 L_P(\eta)=\tfrac12\norm{P_\eta(\cdot\mid s,a)-\widehat q}^2,
 \qquad
 L_C(\xi)=\tfrac12\bigl(c_\xi(s,a)-\widehat C\bigr)^2.
\]
For positive learning rates $\gamma_P$ and $\gamma_C$, the updates
$\eta^+=\eta-\gamma_P\nabla L_P(\eta)$ and
$\xi^+=\xi-\gamma_C\nabla L_C(\xi)$ take one gradient step on each
loss. A terminal-cost observation similarly trains $g_{\xi_T}$
at the observed terminal state. For a composite action, the transition
record is taken after its final verified event. A preparation-block
mixture is instead a record for that preparation context. A sensor
record used as a training target is held fixed during these model
updates. In~\eqref{eq:feedback-update}, we differentiate
the endpoint with respect to the parameters of the just-completed
block and use that information at the next start. If an implementation shares
parameters between the models, these differentiation roles and the
fixed target must still be respected.

After each completed action the planner solves the remaining problem
from the measured logical state. The training losses above illustrate
how to use a record of that action. Whether their updates improve
future decisions depends on the errors studied next.
\section{Conditions for Reliable Physical Execution}
\label{sec:certificates}

To use a logical action in a plan we need to establish two facts. Its controller must reach a state from which the final operation can be performed, and that operation must leave the system ready for the next action. For instance, a manipulator can be within the position tolerance and still be moving too fast for deposition. We make explicit which of these facts the fuzzy discrepancy can establish.

\subsection{A certified logical interface and a sound decoder}
\label{sec:certified-graph}

Choose a set of logical states $\cS_{\rm cert}\subseteq\cS$. For each $s\in\cS_{\rm cert}$, choose a nonempty initiation set
$I_s\subseteq\mathcal X_{\rm safe}\cap\operatorname{val}^{-1}(s)$.
An initiation set includes every physical condition needed to start the next action, such as speed, available resources, and monitored task memory. Let $A(s)\subseteq\cA$ be a set of admitted implementations, and let $T(s,a)\in\cS_{\rm cert}$ be their fixed, intended complete successor. Put $A(s)=\varnothing$ outside $\cS_{\rm cert}$ and at goals, where execution stops. Write
$\mathcal E=\{(s,a):s\in\cS,\ a\in A(s)\}$ for the certified edge set. All preconditions must hold on $I_s$. The execution conditions below are uniform over every entry state in $I_s$ and every admissible history of an edge. When a quantity such as $m_a$ or $K_a$ depends on the edge, we suppress the source $s$ in its subscript. A state is \emph{winning} if this graph contains a finite path from it to $\cG$.

For the guarantees below, search uses the certified effects $T$ and sets $s^d=T(s,a)$. The predictor $\widehat T_i$ of Section~\ref{sec:problem} may suggest other successors, but the planner must verify them before using them. We allow numerical updates to the world model provided they preserve the certified effects, initiation sets, and uniform execution conditions. Changing the certified graph requires a new argument for execution and progress.

To define observable certificates, express each grounded physical atom as
$\operatorname{val}(x)\models L_\ell\Longleftrightarrow g_\ell(x)\geq0$, where $g_\ell$ is a dimensionless signed guard. For local tests we extend the valuation by the finitely many additional guards needed for initiation, readiness, or confirmation, using the same sign convention. On a fixed mode branch suppose $g_\ell$ is $L_\ell^g$-Lipschitz in the continuous state, $\|\widehat x^c-x^c\|\leq\delta_x$, and the implemented guard $\widetilde g_\ell$ satisfies $|\widetilde g_\ell(y)-g_\ell(y)|\leq\delta_{g,\ell}$ for every possible measurement $y$ on this branch. The nonnegative quantities $\delta_x$ and $\delta_{g,\ell}$ bound observation and grounding error, respectively. Then
\begin{equation}\label{eq:atomerror}
 |\widetilde g_\ell(\widehat x)-g_\ell(x)|
 \leq b_\ell:=L_\ell^g\delta_x+\delta_{g,\ell},
 \qquad b_g=\max_\ell b_\ell.
\end{equation}
The maximum includes every guard used in the certified interface. Under the exact sensor assumption~\eqref{eq:exact-sensors}, $\delta_x=0$. Exact static relations, event memory, and monitored discrete modes have signed values $\pm1$ and zero error. We check their values directly. The bounded observation extension requires these discrete observations to remain correct.

For a formula $\phi$, define its signed robustness $r_\phi(x)$ recursively by
\begin{equation}\label{eq:robustness}
\begin{aligned}
 r_{L_\ell}&=g_\ell,&
 r_{\phi\wedge\chi}&=\min(r_\phi,r_\chi),&
 r_{\forall o\,\phi(o)}&=\min_{o\in\mathcal O}r_{\phi(o)},\\
 r_{\neg\phi}&=-r_\phi,&
 r_{\phi\vee\chi}&=\max(r_\phi,r_\chi),&
 r_{\exists o\,\phi(o)}&=\max_{o\in\mathcal O}r_{\phi(o)}.
\end{aligned}
\end{equation}
Here $\chi$ is another formula and $o$ is the quantified object variable. All scores refer to the same physical state. We expand other connectives into these operations. The observed score $\widehat r_\phi$ uses $\widetilde g_\ell(\widehat x)$ in the same recursion. For a fixed margin $m>0$, the test declares $\phi$ true if $\widehat r_\phi\geq b_g+m$ and false if $\widehat r_\phi\leq-b_g-m$. Between these thresholds the result is inconclusive.

The decoder returns $s$ if these tests establish the truth values of all dynamic atoms and verify the invariant. Otherwise it returns $\bot$. We require that it return $s$ for every $x\in I_s$ and every permitted observation. For this decoder, a sufficient condition is a true score of at least $m+2b_g$ for the invariant and each literal describing $s$, including its negated atoms. With exact sensing and grounding, a direct proof can instead use the exact Boolean tests, including their specified outcomes at equality. Appendix~\ref{app:bounds} takes this approach.

Certifying a valuation establishes membership in $\operatorname{val}^{-1}(s)$. Membership in its subset $I_s$ may require additional bounds on speed or resources. We establish these by separate guards or by an invariant proved for the preceding execution. The initial condition must supply the same guarantee.

For each edge, let $\operatorname{Ready}_a$ be the formula expressing all prerequisites for the final operation, including monitored events. Under the margin rule, readiness is certified only when the test declares this formula true. A completion procedure $\mathfrak C_a$ then performs any discrete commit, confirmation, and required holding. For \emph{every} accepted test, including early acceptance at a large loss, $\mathfrak C_a$ must operate safely, take at most $q_a\in\mathbb N_0$ further samples, and return a verified endpoint in $I_{T(s,a)}$ with all effects and frame conditions satisfied. This requirement covers any delay between the test and the commit. With no discrete commit, the procedure can simply verify the current endpoint. For deposition or acquisition it must verify the event and its resulting state.

Some edges, such as the final satellite declaration in Section~\ref{sec:examples}, require no preparation. For these edges the readiness test must accept throughout the initiation set. Applying the verified procedure directly gives the duration bound $K_a=q_a$, possibly zero. The correction hypotheses below apply to edges requiring preparation.

\subsection{Error and context bounds for the fuzzy correction}
\label{sec:correction-bounds}

Use the discrepancy $r_j$, loss $\mathcal L_j$, and chain matrix $J_j$ from~\eqref{eq:fuzzy-loss}--\eqref{eq:sensitivity-chain}. At a permissible joining point of piecewise fuzzy maps, $J_j$ denotes the chosen chain matrix satisfying $J_j^\top r_j(\psi_j)=\nabla\mathcal L_j(\psi_j)$, even if the residual itself has no derivative there. Let $\delta_{r,a}$, $\delta_{J,a}$, and $G_a$ be uniform nonnegative constants such that
\begin{equation}\label{eq:feedback-errors}
 \|\widehat r_j-r_j(\psi_j)\|\leq\delta_{r,a},\qquad
 \|\widehat J_j-J_j\|\leq\delta_{J,a},\qquad
 \|\widehat J_j\|\leq G_a.
\end{equation}
With exact endpoint observations and exact evaluation of the fixed fuzzy maps, $\delta_{r,a}=0$ even if MPC predicts the motion incorrectly. If the other factors in~\eqref{eq:sensitivity-chain} are exact, bounds $\|D\Phi_a\|\leq L_{\Phi,a}$ and $\|D_\psi W_\psi\|\leq L_{W,a}$, together with $\|\widehat S_j-S_j\|\leq\delta_{S,a}$, give
$\|\widehat J_j-J_j\|\leq L_{\Phi,a}L_{W,a}\delta_{S,a}$.
If several factors are inexact, a telescoping expansion of the difference of the two products gives a term for each factor. Small errors in predicted endpoints alone give no bound on derivative errors. The required regularity concerns the entire closed-loop map, including any environmental response and the selected MPC solution branch.

Choose $\overline\ell_a\geq0$ so that the loss after the initial block satisfies $\mathcal L_0(\psi_0)\leq\overline\ell_a$.
One may bound the initial residual directly. Alternatively, if $\mathsf M_a$ concatenates $n_{{\rm part},a}$ marginals from partitions of $\mathcal V$, take $\overline\ell_a=n_{{\rm part},a}$. Each marginal and its target belong to the same simplex, whose Euclidean diameter is at most $\sqrt{2}$.

The loss evaluated at a fixed parameter can change when the next block starts at a different physical state. We use $\delta_{{\rm ctx},a}\geq0$ to bound the increase at the updated parameter,
\begin{equation}\label{eq:context-drift}
 \mathcal L_{j+1}(\psi_{j+1})
 \leq\mathcal L_j(\psi_{j+1})+\delta_{{\rm ctx},a}.
\end{equation}
Both sides use the new parameter. The right side evaluates it at the old start, while the left side uses the new start and history. The bound must cover physical motion, holding, and any changes to the raw proposal or feedback history. For example, with exact observations and all other arguments fixed, the derivative of the residual with respect to the continuous starting state is
\[
 D_{x^c}r=D\Phi_a(E)\bigl(D_{x^c}E+D_\theta E\,D_{x^c}W_\psi\bigr).
\]
Here $E$ is the endpoint map at fixed history and the derivative $D_{x^c}E$ holds the MPC parameters fixed. If both starts lie on one mode branch and $\|D_{x^c}r\|\leq L_x$ and $\|r\|\leq R_x$ along the segment joining them, the mean value theorem bounds this contribution to the change in loss by $R_xL_x\|x_{j+1}^c-x_j^c\|$. Changes in other arguments require their own bounds.

\subsection{Finite correction to a verified physical successor}
\label{sec:interface-lemma}

\begin{lemma}[Finite preparation and verified completion]\label{lem:interface}
Under~\eqref{eq:atomerror}, $|\widehat r_\phi-r_\phi|\leq b_g$ for every formula $\phi$. Thus every truth value declared by the margin test is correct.

Consider an edge $(s,a)$ requiring preparation. Use the margin test for readiness and the completion procedure of Section~\ref{sec:certified-graph}. Suppose every required block can be executed, including its MPC solves, and that preparation and intervening holds are safe and preserve the required frame conditions. Let $\mathcal L_0(\psi_0)\leq\overline\ell_a$ and assume~\eqref{eq:feedback-errors} and~\eqref{eq:context-drift}. For every update, the entire segment $[\psi_j,\psi_{j+1}]$ must lie in $\Psi$ and in a region where $\mathcal L_j$ is defined and has an $L_a$-Lipschitz gradient, $L_a>0$.

Choose constants $\nu_a$ and $\alpha_a$ with
$0<\nu_a\leq L_a$, $0<\alpha_a<1/L_a$, and $2\delta_{J,a}^2<\nu_a$. Define
\begin{equation}\label{eq:feedback-contraction}
 \rho_a=1-\alpha_a(\nu_a-2\delta_{J,a}^2),\quad
 d_a=\alpha_aG_a^2\delta_{r,a}^2+\delta_{{\rm ctx},a},\quad
 \ell_{\infty,a}=\frac{d_a}{1-\rho_a}.
\end{equation}
Let $\ell_{{\rm acc},a}>\ell_{\infty,a}$ be a threshold for which every admissible block endpoint $y$ satisfying
\[
 \tfrac12\|\mathsf M_a(Q_{s,a}(y)-e_{T(s,a)})\|^2
 \leq\ell_{{\rm acc},a}
\]
satisfies $r_{\operatorname{Ready}_a}(y)\geq m+2b_g$. This implication must cover every readiness condition omitted from the loss. At each update above this threshold, assume
\begin{equation}\label{eq:gradient-dominance}
 \|\nabla\mathcal L_j(\psi_j)\|^2
 \geq2\nu_a\mathcal L_j(\psi_j)
 \qquad\text{whenever }\mathcal L_j(\psi_j)>\ell_{{\rm acc},a}.
\end{equation}
After each block, invoke $\mathfrak C_a$ if the readiness test accepts. If the test is false or inconclusive and a retry is available, take the update~\eqref{eq:feedback-update} and execute the next block. Given an allowance of at least $J_a+1$ blocks, the action reaches a verified endpoint in $I_{T(s,a)}$ within $K_a$ execution samples, where
\begin{equation}\label{eq:duration}
 \begin{split}
 K_a&=m_a(J_a+1)+q_a,\\
 J_a&=\begin{cases}
 0,&\overline\ell_a\leq\ell_{{\rm acc},a},\\[2pt]
 \displaystyle\left\lceil
 \frac{\log\big((\overline\ell_a-\ell_{\infty,a})/
 (\ell_{{\rm acc},a}-\ell_{\infty,a})\big)}
 {-\log\rho_a}\right\rceil,&\overline\ell_a>\ell_{{\rm acc},a}.
 \end{cases}
 \end{split}
\end{equation}
Here $J_a$ bounds the number of updates. Computation and holding outside the indicated samples count toward the additional time in Theorem~\ref{thm:main}.
\end{lemma}
\begin{proof}
Negation preserves absolute error. Finite minima and maxima are nonexpansive in the sup norm, so structural induction in~\eqref{eq:robustness} gives the formula error bound. The same induction gives
$r_\phi(x)>0\Rightarrow\operatorname{val}(x)\models\phi$ and
$r_\phi(x)<0\Rightarrow\operatorname{val}(x)\not\models\phi$.
In particular, a positive minimum verifies every conjunct or instance of a universal quantifier, whereas a positive maximum supplies a witness for a disjunction or existential quantifier. The reverse sign gives the corresponding failure test. We make no inference from a zero score.

If $\ell_j=\mathcal L_j(\psi_j)\leq\ell_{{\rm acc},a}$, the readiness assumption gives a true score of at least $m+2b_g$ and hence an observed score of at least $m+b_g$. Thus the test accepts. Every update therefore occurs at $\ell_j>\ell_{{\rm acc},a}$, where~\eqref{eq:gradient-dominance} applies.

At such an iterate put $g_j=\nabla\mathcal L_j(\psi_j)$ and
$e_j=\widehat J_j^\top\widehat r_j-g_j$.
Decomposing the gradient error as
$e_j=(\widehat J_j-J_j)^\top r_j(\psi_j)+\widehat J_j^\top(\widehat r_j-r_j(\psi_j))$
and applying~\eqref{eq:feedback-errors} gives
\[
 \|e_j\|\leq\delta_{J,a}\sqrt{2\ell_j}+G_a\delta_{r,a},
 \qquad
 \|e_j\|^2\leq4\delta_{J,a}^2\ell_j+2G_a^2\delta_{r,a}^2.
\]
The smoothness estimate along the update segment gives
\begin{align*}
 \mathcal L_j(\psi_{j+1})
 &\leq\ell_j-\alpha_a\langle g_j,g_j+e_j\rangle
               +\tfrac12 L_a\alpha_a^2\|g_j+e_j\|^2\\
 &=\ell_j-\tfrac{\alpha_a}{2}\|g_j\|^2+\tfrac{\alpha_a}{2}\|e_j\|^2
       -\tfrac{\alpha_a}{2}(1-\alpha_a L_a)\|g_j+e_j\|^2 .
\end{align*}
The last term is nonpositive. Using the bounds on $e_j$ and $g_j$ and then adding the change of context in~\eqref{eq:context-drift} yields
\begin{equation}\label{eq:loss-bound}
 \ell_{j+1}\leq\rho_a\ell_j+d_a,\qquad
 \ell_j\leq\ell_{\infty,a}+\rho_a^j(\overline\ell_a-\ell_{\infty,a}).
\end{equation}
The first inequality holds for each retry. Subtracting $\ell_{\infty,a}$ and iterating gives the second at every block reached, including the accepting block. Our choices imply $0<\rho_a<1$. If $\overline\ell_a\leq\ell_{{\rm acc},a}$, the first block suffices. Otherwise $J_a$ in~\eqref{eq:duration} is the least nonnegative integer for which
\[
 \rho_a^{J_a}(\overline\ell_a-\ell_{\infty,a})
   \leq\ell_{{\rm acc},a}-\ell_{\infty,a}.
\]
Consequently, if block $J_a$ is reached, its test accepts. Earlier acceptance invokes the same valid completion procedure. Counting block zero and the final $q_a$ samples gives~\eqref{eq:duration}.
\end{proof}

The number $\ell_{\infty,a}$ is the fixed point of the affine upper bound in~\eqref{eq:loss-bound}. The actual loss can fall below it. The condition $\ell_{\infty,a}<\ell_{{\rm acc},a}$ is equivalent to
\[
 2\delta_{J,a}^2+
 \frac{G_a^2\delta_{r,a}^2+\delta_{{\rm ctx},a}/\alpha_a}{\ell_{{\rm acc},a}}<\nu_a.
\]
Exact sensing and evaluation of the fuzzy maps remove the residual error. The Jacobian error and the change of context can persist under plant mismatch. For an integer cap of $L_{\rm cap}\geq1$ blocks, including the initial block, a sufficient test under the other hypotheses of the lemma is
\begin{equation}\label{eq:cap-test}
 \rho_a^{L_{\rm cap}-1}\overline\ell_a+
 (1-\rho_a^{L_{\rm cap}-1})\ell_{\infty,a}
 \leq \ell_{{\rm acc},a},\qquad
 d_a<(1-\rho_a)\ell_{{\rm acc},a}.
\end{equation}
In particular, twenty blocks allow nineteen updates that can affect the outcome. A failure of this test can reflect a loose context bound. A direct analysis of the carried physical state can still prove completion, as in Appendix~\ref{app:bounds}.

For example, let $e$ be the position error relative to the target, $\kappa>0$ the allowed distance and $\varsigma>0$ a scale. Take the position guard to be $1-\|e\|/\kappa$ and the loss to be $\|e\|^2/(2\varsigma^2)$. With $m+2b_g<1$ the threshold $\kappa^2(1-m-2b_g)^2/(2\varsigma^2)$ ensures the required robustness for this guard. Additional readiness conditions must hold on the same sublevel set.

The gradient bound~\eqref{eq:gradient-dominance} has the form of a Polyak--{\L}ojasiewicz inequality with zero comparison value \citep{karimi2016linear}. Here it is required only at iterates above the acceptance threshold. For example, since $\nabla\mathcal L_j=J_j^\top r_j$, it suffices that $\|J_j^\top r_j\|\geq\sqrt{\nu_a}\|r_j\|$ along these residuals. Only the action of $J_j^\top$ on the realized residual matters. A nontrivial null space is allowed, but a residual in that null space at a loss above the threshold violates~\eqref{eq:gradient-dominance}. Projecting or rejecting a step also requires a new descent argument.

\subsection{Execution costs and planning-cost error}
\label{sec:cost-envelopes}

First set the terminal and length charges in~\eqref{eq:real-mission-objective} to zero. Section~\ref{sec:theory} incorporates them by augmenting the planning state. For an edge $(s,a)\in\mathcal E$, let $c(s,a)\geq0$ be its stationary reference cost. Let $C(s,a;\mathfrak h)\geq0$ denote its realized cost from history $\mathfrak h$, including all attempts up to verified completion. We suppress the dependence on the underlying physical state and environment, which need not be recoverable from the observations. Thus $C_i=C(s_i,a_i;\mathfrak h_i)$ on an executed mission. Let $\beta\geq0$ and $\eps_i\geq0$ satisfy
\begin{equation}\label{eq:costerrors}
 |C(s,a;\mathfrak h)-c(s,a)|\leq\beta,
 \qquad \|\widehat c_i-c\|_\infty\leq\eps_i,
\end{equation}
where the sup norm is the largest absolute error on the edges under consideration. For a fixed start and budget it suffices to cover all edges on feasible comparison plans, even those that search never visits. The first bound must hold at every occurrence of these edges on the forced executions of Section~\ref{sec:comparison}. The cost includes the commit and confirmation, and any charged waiting or computation. We exclude holding after mission termination.

A direct bound on the error in predicting execution cost,
$|\widehat c_i(s,a)-C(s,a;\mathfrak h)|\leq\delta_{R,i}$,
uniform over the comparison edges and their admissible histories, permits the choice $\eps_i=\delta_{R,i}+\beta$ by the triangle inequality. Conversely, the separate bounds in~\eqref{eq:costerrors} give direct error at most $\eps_i+\beta$. If observations are rewards to be maximized, we first convert them to mission-cost units and sign. Establishing $\beta$ requires controlling the total cost up to stopping. Even with a smooth running cost, a small perturbation may require a whole additional block. The updates in Section~\ref{sec:model-updates} may improve $\widehat c_i$, but their definition alone gives no rate for $\eps_i$.
\section{Completion and Cost of Receding-Horizon Planning}
\label{sec:theory}

Even if every selected action succeeds, a planner can alternate indefinitely between two states. To guarantee progress we require a feasible continuation within a decreasing action budget. We then bound the cost of repeatedly choosing just the first action of an approximately optimal continuation.

\subsection{The remaining action budget}
On the certified graph of Section~\ref{sec:certified-graph}, let $d(s)$ be the fewest actions needed to reach a goal from $s$. Thus $d(g)=0$ at a goal and $d(s)=+\infty$ if no such path exists. Choose $B\in\mathbb N_0$ with $B\geq d(s_0)$ and set $b_0=B$. Call the augmented state $z=(s,b)$ \emph{viable} if $s\in\cS_{\rm cert}$, $b\in\{0,\ldots,B\}$ and $d(s)\leq b$. Here $b$ counts the remaining actions, and $z$ denotes a planning state, distinct from the MPC prediction variables in~\eqref{eq:nominal-mpc}. At a viable non-goal state the admissible set and successor are
\begin{equation}\label{eq:budget}
 A_B(s,b)=\{a\in A(s):d(T(s,a))\leq b-1\},\qquad
 z^+=(T(s,a),b-1).
\end{equation}
We stop at the first goal and carry the remaining budget into the next search. If $b=d(s)$, an admissible action must start a path with the fewest possible actions. If $b>d(s)$, the planner can take a detour, even a self-loop. A stored path from the proposed successor to a goal in at most $b-1$ actions certifies the test without an exact computation of $d$. Restricting search to actions with such witnesses can affect cost. We measure search error against the full feasible set.

Let $V(s,b)$ be the least reference cost of a goal-reaching path of at most $b$ actions, stopped on first goal entry, and write $V(z)=V(s,b)$ for $z=(s,b)$. For viable non-goal pairs with $b\geq1$, it satisfies
\begin{equation}\label{eq:bellman}
 V(s,b)=\min_{a\in A_B(s,b)}\{c(s,a)+V(T(s,a),b-1)\},
 \qquad V(g,b)=0\quad(g\in\cG,\ b\geq0).
\end{equation}
The recursion terminates because $b$ decreases. Let $N=|\cS\setminus\cG|$ count all non-goal logical states. If $B\geq N$, then $V(s_0,B)=V_{\rm all}^*(s_0)$, the optimum over \emph{all} certified finite goal-reaching paths for $c$. Indeed, deleting cycles of nonnegative reference cost leaves a simple path with at most $N$ actions and no greater reference cost. Uniform executability on $I_s$ allows the shortened path to use the same suffix from a different physical state. Its physical cost can change.

\paragraph{Terminal and length charges.}
For a non-goal start we can absorb the additional terms of~\eqref{eq:real-mission-objective} into the edge costs. This gives a pathwise version of the objective in \citet[Eq.~(48)]{kungurtsev2026mission}. Write $c_0(s,a)\geq0$ for the unaugmented reference action cost and let $g_{\rm ref}$ be a nonnegative reference terminal charge on $\cG$, extended by zero outside $\cG$. After $j=B-b$ actions use
\[
 c^\rho(s,b,a)=c_0(s,a)+\rho(j+1)-\rho(j)+g_{\rm ref}(T(s,a)).
\]
The length increments sum to $\rho(M)$, and only the last edge can carry a terminal charge. Add the same length increment to the realized and estimated costs. On a goal-entering edge also add $g^\star$ evaluated at the physical endpoint to the realized cost and $\widehat g_i$ evaluated at the logical goal to the estimate.

With these charges, $c(s,a)$, $C_i$ and $\widehat c_i(s,a)$ below denote the augmented costs at the budget of the edge in question. In particular, an edge at depth $j$ of search $i$ uses remaining budget $b_i-j$. The bounds in~\eqref{eq:costerrors} then apply to triples $(s,b,a)$ and include terminal discrepancies. For unrestricted paths the same increments are indexed directly by the number of actions taken. Cycle deletion still preserves a reference optimum for $B\geq N$ because it leaves the logical goal unchanged and cannot increase $\rho(M)$. If the initial state is already a verified goal, no decisions are needed and the realized and optimal physical costs both equal $g^\star(x_0)$.

\subsection{Lookahead, search error and continuation values}
At a viable non-goal boundary $i$, let $z_i=(s_i,b_i)$ be the current planning state. Freeze $\widehat c_i$ and a continuation estimate $U_i$ on viable augmented states. Take $h_i=\min(H_i,b_i)$ with $H_i\geq1$. Here $H_i$ counts \emph{symbolic actions}, independently of the MPC prediction horizon. Let $\mathcal F_i$ consist of all prefixes from $z_i$ that obey~\eqref{eq:budget} and stop at the first goal or at depth $h_i$, whichever comes first. We call the last state of each prefix its \emph{frontier state}. Denote local predicted states and actions by $s_{j|i},a_{j|i}$, with $s_{0|i}=s_i$ and $z_{j|i}=(s_{j|i},b_i-j)$. For $\mathbf a=(a_{0|i},\ldots,a_{\ell-1|i})\in\mathcal F_i$, evaluate
\begin{equation}\label{eq:objective}
 \widehat J_i(\mathbf a)=\sum_{j=0}^{\ell-1}\widehat c_i(s_{j|i},a_{j|i})+U_i(z_{\ell|i}),
 \qquad 1\leq\ell\leq h_i.
\end{equation}
Set $U_i(g,b)=0$ at goals because the entering edge already carries any terminal charge. On other frontiers put $U_i(s,b)=\widehat U_i(s,B-b)$. This recovers~\eqref{eq:general-rh-objective} on the certified graph with the length increments included.

Let $\widehat{\mathbf a}_i\in\mathcal F_i$ be the prefix returned by search or by the backup rule. Its search error is bounded by $\sigma_i\geq0$ if
\[
 \widehat J_i(\widehat{\mathbf a}_i)
 \leq \min_{\mathbf a\in\mathcal F_i}\widehat J_i(\mathbf a)+\sigma_i.
\]
For example, subtracting a valid lower bound on the full minimum from the incumbent value supplies such a $\sigma_i$ \citep{hansen2007anytime}. A lower bound for a restricted search need not remain valid when pruned prefixes are included.

Execute the first action $a_i$ of the returned prefix, verify the successor, set $b_{i+1}=b_i-1$, and replan. One way to maintain a backup is to begin with a complete feasible plan and accept a replacement prefix only with a feasible suffix from its frontier within the remaining budget. After executing the first action, retain the rest of this complete plan. Truncating it at the next horizon or goal always gives a candidate in $\mathcal F_{i+1}$ if another decision is needed.

A separate error concerns the cost beyond the search horizon. Assume a bound $\tau_i\geq0$ such that
\begin{equation}\label{eq:tail}
 \abs{U_i(z)-V(z)}\leq\tau_i
 \quad\text{for every frontier state of every prefix in }\mathcal F_i.
\end{equation}
This includes the frontier of a reference-optimal prefix even if the search prunes it. An admissible heuristic supplies a lower bound on $V$, which alone need not control the size of the underestimate. Given certified bounds $\underline V_i(z)\leq V(z)\leq\overline V_i(z)$, their midpoint has error at most $(\overline V_i(z)-\underline V_i(z))/2$. For example, one can minimize a lower bound on the edge costs and use the reference cost of a feasible backup as an upper bound. If $H_i\geq b_i$, viability forces all feasible prefixes to end at a goal, so one can set $\tau_i=0$.

\subsection{Completion and comparison with physical execution}
\label{sec:comparison}

Let $\mathcal P_B$ consist of the certified action sequences from $s_0$ that first reach a goal within $B$ actions. To compare their physical costs, fix the initial physical state, internal memory, causal laws for disturbances and observations, and all external inputs to those laws, including any random draws. Also fix the rules for deliberation, holding, solver selection, tie breaking, correction, learning, stopping and cost accounting.

For $P\in\mathcal P_B$, a \emph{forced execution} replaces the planner's proposed action at each boundary by the corresponding action of $P$. It gives the controller no advance knowledge of the remaining sequence. All updates use the executed action. Forcing a proposal that the planner would make anyway changes nothing, including the time and cost of deliberation. Different action sequences can induce different disturbances and elapsed times because the fixed laws can respond to the history. Each plan thus has a definite reference cost $J_c(P)$ and realized cost $J_{\rm phys}(P)$. Write
\[
 J_B^{\rm phys,*}=\min_{P\in\mathcal P_B}J_{\rm phys}(P).
\]
Under the hypotheses below this is a minimum over a finite nonempty set of successful plans. It is a pathwise benchmark. The planner need not know which sequence would attain it. We omit $P$ for the sequence actually chosen.

\begin{theorem}[Finite completion and pathwise performance]\label{thm:main}
Let $x_0\in I_{s_0}$ with $s_0\notin\cG$ and $B\geq d(s_0)$. Suppose the following conditions hold on the planned execution and every forced comparison history.
\begin{enumerate}
 \item The decoder returns $s$ throughout each $I_s$ for every permitted observation. This may follow from a margin test or from exact evaluation of the guards and event record.
 \item On each certified edge $(s,a)$, the implementation safely reaches and verifies an endpoint in $I_{T(s,a)}$ within $K_a$ execution samples, uniformly over its initiation set and admissible histories. This may follow from Lemma~\ref{lem:interface} or a direct proof. The guarantee includes any holding within the action.
 \item At each non-goal decision the planner or its backup returns a prefix in $\mathcal F_i$ within the allotted time. Holding during deliberation is safe and preserves $I_{s_i}$.
\end{enumerate}

Let $t_{\rm gap}\geq0$ bound the additional time per action for deliberation, sensitivity computation, holding, verification and all other delays outside the samples counted by $K_a$. Then the receding-horizon procedure reaches a verified goal safely in $M\leq B$ actions. Its elapsed time $T_{\rm goal}$ satisfies
\begin{equation}\label{eq:timebound}
 T_{\rm goal}\leq B(\Delta t\,\overline K+t_{\rm gap}),
 \qquad\overline K=\max_{(s,a)\in\mathcal E}K_a.
\end{equation}
For the cost bounds assume~\eqref{eq:costerrors}. The physical bound $\beta$ must cover every edge occurrence on every forced execution in $\mathcal P_B$. At each actual decision $i$, the estimation bound $\eps_i$ must cover all edges in $\mathcal F_i$, including those on unexamined prefixes. With the search error $\sigma_i$ and the frontier bound~\eqref{eq:tail}, define $\varepsilon_i^{\rm dec}=2(h_i\eps_i+\tau_i)+\sigma_i$. The reference and realized costs of the executed mission satisfy
\begin{align}
 0\leq J_c-V(s_0,B)&\leq\sum_{i=0}^{M-1}\varepsilon_i^{\rm dec},
 \qquad J_c=\sum_{i=0}^{M-1}c(s_i,a_i),\label{eq:referencebound}\\
 J_{\rm phys}&\leq V(s_0,B)+B\beta+\sum_{i=0}^{M-1}\varepsilon_i^{\rm dec}.\label{eq:physicalbound}
\end{align}
For the forced executions defined above,
\begin{equation}\label{eq:physicaloracle}
 0\leq J_{\rm phys}-J_B^{\rm phys,*}
 \leq 2B\beta+\sum_{i=0}^{M-1}\varepsilon_i^{\rm dec}.
\end{equation}
If $B\geq N$, the reference comparator in~\eqref{eq:referencebound}--\eqref{eq:physicalbound} is the unrestricted certified optimum $V_{\rm all}^*(s_0)$.
\end{theorem}
\begin{proof}
The initial pair $(s_0,B)$ is viable. At any viable non-goal pair, the first edge of a shortest path in number of actions has a successor of distance $d(s)-1\leq b-1$. Thus $A_B(s,b)$ is nonempty, and truncating that path at the horizon or goal gives a feasible prefix. Each forced sequence also obeys~\eqref{eq:budget}, since its own suffix witnesses viability at every step.

Holding preserves the current initiation set. The execution guarantee then realizes each selected edge safely and places its endpoint in the next initiation set, where the decoder verifies the predicted state. By induction, every reached pair is viable and $b_i=B-i$. At $b_i=0$, viability gives $d(s_i)=0$, hence $s_i\in\cG$. Thus $M\leq B$. Summing $\Delta t\,K_{a_i}+t_{\rm gap}$ over the executed actions proves~\eqref{eq:timebound}. If the application requires the goal to persist after termination, a separate controller must ensure this.

Replace $\widehat c_i,U_i$ in~\eqref{eq:objective} by $c,V$ to obtain $J_i$. Every prefix in $\mathcal F_i$ has a feasible continuation by viability. Appending an optimal tail realizes $J_i$ as the cost of a complete path from $z_i$. Conversely, truncating any optimal path at the frontier and replacing its suffix by an optimal tail preserves its cost. Thus $\min_{\mathcal F_i}J_i=V(z_i)$.

For each candidate $\mathbf a$ the error $|\widehat J_i(\mathbf a)-J_i(\mathbf a)|$ is at most $h_i\eps_i+\tau_i$ since there are at most $h_i$ edges and one frontier value. Let $\widehat{\mathbf a}=\widehat{\mathbf a}_i$ and take $\mathbf a^*$ minimizing $J_i$ on $\mathcal F_i$. Applying this bound to the two prefixes gives
\begin{align*}
 J_i(\widehat{\mathbf a})
 &\leq\widehat J_i(\widehat{\mathbf a})+h_i\eps_i+\tau_i\\
 &\leq\widehat J_i(\mathbf a^*)+\sigma_i+h_i\eps_i+\tau_i\\
 &\leq V(z_i)+2(h_i\eps_i+\tau_i)+\sigma_i.
\end{align*}
After $a_i$, the remaining part of $\widehat{\mathbf a}$ followed by an optimal tail from its frontier is feasible from $z_{i+1}$. Thus
$V(z_i)\leq c(s_i,a_i)+V(z_{i+1})\leq J_i(\widehat{\mathbf a})$,
where the first inequality follows from~\eqref{eq:bellman}. Consequently the Bellman residual satisfies
\begin{equation}\label{eq:residual}
 0\leq c(s_i,a_i)+V(z_{i+1})-V(z_i)\leq\varepsilon_i^{\rm dec}.
\end{equation}
Although $\widehat c_i$ and $U_i$ may change at each step, the same reference value $V$ appears in all these inequalities. Summation therefore telescopes, with $V(z_M)=0$, proving~\eqref{eq:referencebound}. Since $|J_{\rm phys}-J_c|\leq M\beta$, this also gives~\eqref{eq:physicalbound}.

Every path in $\mathcal P_B$ has physical cost within $B\beta$ of its reference cost. Taking minima over this finite set gives
$\abs{J_B^{\rm phys,*}-V(s_0,B)}\leq B\beta$.
Together with~\eqref{eq:physicalbound} this proves the upper bound in~\eqref{eq:physicaloracle}. For the lower bound, the realized sequence belongs to $\mathcal P_B$. Forcing it reproduces the initial decision and execution, hence the same next history. Induction reproduces the entire mission at the same cost. Finally, cycle deletion gives $V(s_0,B)=V_{\rm all}^*(s_0)$ when $B\geq N$.
\end{proof}

\paragraph{Why the physical comparison retains the budget.}
Suppose the forced executions extend consistently to all finite certified goal-reaching paths, preserving the costs on $\mathcal P_B$. If $C=c$ throughout this class, $B\geq N$ preserves an unrestricted physical optimum. When $\beta>0$, even a zero-cost cycle can change a physical variable omitted from the logical state. For example, take one non-goal state $s$, one goal and two actions at $s$. A loop of zero reference and physical cost sets an initially unset binary flag. The set $I_s$ permits both flag values. The exit has reference cost one and physical cost $1+\beta$ before the loop and $1-\beta$ afterwards, with $0<\beta<1$. The budget $B=N=1$ preserves the reference optimum but increases the least physical cost by $2\beta$.

In general let $J_{\rm all}^{\rm phys,*}$ be the infimum over all such finite paths. A comparison with this infimum adds $\Delta_B^{\rm phys}=J_B^{\rm phys,*}-J_{\rm all}^{\rm phys,*}\geq0$ to the upper bound in~\eqref{eq:physicaloracle}. Comparing with arbitrary continuous controllers would also require bounding the loss from restricting the action library.

\subsection{A bound for a fixed cost estimate}
When $\widehat c$ is fixed throughout the mission, we can charge its error once on each of two complete paths. Denote by $J_{\widehat c}(P)$ the sum of the estimated costs on $P$ and by $\widehat V$ the optimum in~\eqref{eq:bellman} with table $\widehat c$. The budget keeps this recursion finite even if some estimates are negative. Under the execution and physical cost assumptions of Theorem~\ref{thm:main}, suppose $|U_i(z)-\widehat V(z)|\leq\widehat\tau_i$ at every feasible frontier and $\|\widehat c-c\|_\infty\leq\eps$ on the edges of all paths in $\mathcal P_B$. Then
\begin{equation}\label{eq:frozen}
 0\leq J_{\rm phys}-J_B^{\rm phys,*}
 \leq 2B(\eps+\beta)
       +\sum_{i=0}^{M-1}(2\widehat\tau_i+\sigma_i).
\end{equation}
Indeed, applying the proof of~\eqref{eq:residual} with $\widehat c$ as the reference gives
\[
 J_{\widehat c}-\widehat V(z_0)\leq\sum_{i=0}^{M-1}(2\widehat\tau_i+\sigma_i).
\]
On every comparison path $P$, $|J_{\rm phys}(P)-J_{\widehat c}(P)|\leq B(\eps+\beta)$. Apply this inequality to the executed path and to a physical minimizer to obtain~\eqref{eq:frozen}. With exact search the sum vanishes if the lookahead reaches a goal on every prefix or if $U_i=\widehat V$ at every frontier.

\subsection{Cost and action selection across successive missions}

\begin{corollary}[Asymptotic and finite-refinement optimality]\label{cor:asymptotic}
Consider missions satisfying Theorem~\ref{thm:main}, indexed by $n\in\mathbb N_0$, with the same logical model, initial symbolic state, budget $B$, reference costs $c$, and uniform physical certificates. Write $\eps_{n,i},\tau_{n,i},\sigma_{n,i}$ for the three error bounds at decision $i$ in mission $n$, and $\bar\eps_n,\bar\tau_n,\bar\sigma_n$ for their respective maxima over that mission. Let $\beta_n$ be its uniform physical cost error and take $\overline H$ to bound all effective horizons $h_i$ (one may use $B$). The physical optimum $J_{B,n}^{\rm phys,*}$ uses the initial physical state and execution rules of mission $n$. Set
\begin{equation}\label{eq:rn}
 R_n=2(\overline H\bar\eps_n+\bar\tau_n)+\bar\sigma_n.
\end{equation}
Each mission completes within~\eqref{eq:timebound}. Its physical cost $J_{{\rm phys},n}$ satisfies
\begin{equation}\label{eq:asymptotic}
 \begin{aligned}
 0\leq J_{{\rm phys},n}-J_{B,n}^{\rm phys,*}
   &\leq B(R_n+2\beta_n),\\
 \limsup_{n\to\infty}\bigl(J_{{\rm phys},n}-J_{B,n}^{\rm phys,*}\bigr)
   &\leq B\limsup_{n\to\infty}(R_n+2\beta_n).
 \end{aligned}
\end{equation}
In particular, if $R_n\to0$ and $\beta_n\to0$, the physical cost gap tends to zero.

For a viable non-goal state $(s,b)$ and an admitted action $a$, let $\Gamma(s,b,a)$ be the excess reference cost of choosing $a$ and then acting optimally. Define the smallest positive such excess by
\begin{equation}\label{eq:gap}
 \begin{split}
 \Gamma(s,b,a)&=c(s,a)+V(T(s,a),b-1)-V(s,b),\\
 \Delta&=\min\{\Gamma(s,b,a):\Gamma(s,b,a)>0,\ a\in A_B(s,b)\},
 \end{split}
\end{equation}
where the minimum ranges over all viable non-goal pairs $(s,b)$, and $\Delta=+\infty$ if the set is empty. If $R_n<\Delta$, each action selected in mission $n$ minimizes~\eqref{eq:bellman} at the state and budget where it is chosen. The mission then has reference cost $J_{c,n}=V(s_0,B)$. Hence $R_n\to0$ implies reference optimality for all sufficiently large $n$, allowing ties between optimal actions.

If both $R_n<\Delta$ and $\beta_n=0$ hold, the realized cost also attains the physical optimum within budget. This last conclusion extends to all finite certified plans if $B\geq N$ and the cost equality extends to those plans under the same rules. For a deterministic rate $R_n\leq A_{\rm rate}\varrho^n$, where $A_{\rm rate}>0$ and $0<\varrho<1$ are constants, finite identification is guaranteed at any integer
\begin{equation}\label{eq:identification}
 n>\frac{\log(A_{\rm rate}/\Delta)}{\log(1/\varrho)}
\end{equation}
when $0<\Delta<\infty$. If $\Delta=\infty$, every action in $A_B(s,b)$ is reference-optimal at its corresponding viable pair $(s,b)$.
\end{corollary}
\begin{proof}
Bound the sum in~\eqref{eq:physicaloracle} by $BR_n$ and take the upper limit. If $R_n<\Delta$, every executed excess $\Gamma(s_i,b_i,a_i)$ lies in $[0,R_n]$ by~\eqref{eq:residual} and cannot be positive by definition of $\Delta$. Thus each excess is zero. Summing gives the exact reference value, which equals the realized optimum when $\beta_n=0$. Finiteness gives a positive minimum whenever positive excesses exist. The rate claim follows by solving $A_{\rm rate}\varrho^n<\Delta$.
\end{proof}

The bounds concern two time scales. A single mission reaches its goal after finitely many decisions. The comparison across missions allows the estimates to improve but establishes no rate for a particular learning rule. Identification means that the planner eventually selects only reference-optimal actions. It can still alternate between tied minimizers on different missions.

A separate question is whether a correction continued indefinitely would drive the loss to zero. Suppose the nonnegative losses satisfy
$\ell_{j+1}\leq \rho_j\ell_j+d_j$ even after acceptance, with
$0\leq\rho_j\leq\bar\rho<1$ and $d_j\geq0$ tending to zero.
Then, for fixed $k$ and $j>k$,
\[
 \ell_j\leq\bar\rho^{j-k}\ell_k+
       \frac{1-\bar\rho^{j-k}}{1-\bar\rho}\sup_{t\geq k}d_t .
\]
Letting $j$ and then $k$ tend to infinity gives $\ell_j\to0$. Lemma~\ref{lem:interface} requires descent only while the readiness test fails. Its finite stopping result therefore applies without this extra assumption.

\subsection{When does a completed mission attain the optimum?}
\label{sec:plan-thresholds}

The gap from the best to the next distinct reference cost of a complete plan can exceed the smallest positive action gap anywhere in the graph. In fact, summing the nonnegative residuals in~\eqref{eq:gap} along any path in $\mathcal P_B$ gives its excess reference cost. A positive sum must be at least $\Delta$. More generally, for a real-valued cost $D$ on $\mathcal P_B$ put
\[
 D_*=\min_{Q\in\mathcal P_B}D(Q),\qquad
 G_D=\min\{D(P)-D_*:P\in\mathcal P_B,\ D(P)>D_*\},
\]
using $+\infty$ for an empty minimum. Any plan whose excess is strictly below $G_D$ minimizes $D$. Even if the cost estimates change during a mission, physical optimality follows whenever the upper bound in~\eqref{eq:physicaloracle} is strictly below $G_{J_{\rm phys}}$.

For a fixed table and exact complete search the executed plan minimizes $J_{\widehat c}$ by the residual argument for~\eqref{eq:frozen}, even if successive decisions resolve ties differently. Let $\eps$ bound $\|\widehat c-c\|_\infty$, and let $\delta_R$ bound $|\widehat c-C|$ for every occurrence of every edge on every forced plan in $\mathcal P_B$. Here $C$ includes any augmented charges. The respective sufficient conditions for exact optimality are
\begin{equation}\label{eq:path-gap}
 2B\eps<G_{J_c}\quad\text{(reference)},\qquad
 2B\delta_R<G_{J_{\rm phys}}\quad\text{(physical)}.
\end{equation}
To see this, let $P$ be the executed plan, $Q$ a minimizer of $D$, and suppose $|J_{\widehat c}-D|\leq B\delta$ on all plans for some $\delta\geq0$. For a total search error $\sigma\geq0$ with $J_{\widehat c}(P)\leq\min J_{\widehat c}+\sigma$ we have
\[
 D(P)-D(Q)\leq J_{\widehat c}(P)-J_{\widehat c}(Q)+2B\delta
              \leq\sigma+2B\delta .
\]
Apply this with $\delta=\eps$ for $D=J_c$ and $\delta=\delta_R$ for $D=J_{\rm phys}$. We may always take $\delta_R=\eps+\beta$. Exact complete search gives $\sigma=0$. For approximate complete replanning one may take $\sigma=\sum_{i=0}^{M-1}\sigma_i$ by the same residual argument. The strict inequalities in~\eqref{eq:path-gap} matter because at equality a suboptimal plan can tie a minimizer under the estimated costs.

\paragraph{Changes along a prescribed cost perturbation.}
The preceding tests use a bound on every edge error. A particular perturbation may affect two paths almost equally and leave their ordering unchanged. Let $t\geq0$ denote its amplitude, which can differ from the maximum edge error. On an interval where all the estimated edge costs are affine in $t$, write $J_{\widehat c}(P;t)=a_P+t w_P$, with intercept $a_P$ and slope $w_P$. As $t$ increases, a plan $Q$ can overtake a current minimizer $P$ only if $w_Q<w_P$. Equating their costs gives
\begin{equation}\label{eq:directional-switch}
 t_{PQ}=\frac{a_Q-a_P}{w_P-w_Q}.
\end{equation}
Among minimizers at the current amplitude, use one of smallest slope to continue the lower envelope to the right. The earliest strictly later crossing with a smaller-slope competitor gives the next switch if it lies inside the current interval. At a clipping breakpoint recompute the affine pieces and the minimizing set. At the crossing itself, the planner's tie rule determines which plan to evaluate under the desired cost. In particular, switching between reference minimizers can change physical cost.
\section{Three Deterministic Studies of Planning and Execution}
\label{sec:examples}

We vary the plant dynamics, the bias in the tracking reference and
the planner's cost estimates independently. In satellite scheduling
the planner chooses which observations to make and when to empty
the onboard memory. In manufacturing and automated chemistry it
chooses the order in which to use a fixed inventory. The applications
draw on \citet{lemaitre2002agile}, \citet{lu2023graded} and
\citet{burger2020chemist}, respectively. We use synthetic models
small enough to simulate every admissible plan. This lets us compare
the cost of the selected plan with the minimum attainable under the
same control law.

\subsection{Execution and comparison protocol}
The planner uses a fixed table of estimated action costs throughout
each mission. At every verified boundary it searches for a minimum-cost
continuation to the goal, executes the first action and decrements the
remaining budget on success. We use $H_i\geq b_i$, so all viable
search paths reach a goal and $\tau_i=0$. Exact minimization gives
$\sigma_i=0$ in the mathematical model. The implementation treats
improvements of at most $10^{-12}$ as ties.
The reported switching points refer to the underlying cost functions.
Search and verification consume no simulated time.

Both controllers observe the exact state. At every sample they evaluate
the first MPC input using the Riccati solution of the finite-horizon
quadratic problem. The prediction problem has
$\widetilde U=\mathcal U=\R^{n_u}$ and no state constraints.
We check the physical limits on the executed inputs and states at every
sample. Each motion has a budget of 20 blocks, including the first.
The controller stops at the first endpoint that passes the readiness
test and then performs the prescribed operation. If no endpoint passes
within the budget, the mission ends in failure.

Let $Y(y_j)\in\R^{n_p}$ extract the $n_p$ preparation coordinates of
the block endpoint $y_j$, and let $t_a\in\R^{n_p}$ be their target.
The adjustable parameter $\vartheta_j\in\R^{n_p}$ is the tracking
reference in the MPC problem. Starting at $x_j^c$, the nominal
closed-loop prediction for these coordinates is
$F_{\rm nom}x_j^c+S_{\rm nom}\vartheta_j$, where $F_{\rm nom}\in\R^{n_p\times n_x}$ and the
diagonal, nonsingular $S_{\rm nom}\in\R^{n_p\times n_p}$ incorporate all MPC
updates within a block. The world model sets
\[
 \vartheta_j=S_{\rm nom}^{-1}(t_a-F_{\rm nom}x_j^c)+b_a^{\rm wm}+\psi_j.
\]
Here $b_a^{\rm wm}\in\R^{n_p}$ is an imposed bias. Both controllers
recompute the inverse from the new state. \emph{MPC only} sets
$\psi_j=0$ throughout. \emph{Sensitivity feedback} initializes
$\psi_0=0$ at each new action and applies~\eqref{eq:feedback-update}
after each unsuccessful block for which a retry is permitted.
Physical state and incurred costs carry over between blocks and actions.

\paragraph{Fuzzy feedback and the stopping test.}
Write $e=Y(y_j)-t_a$ at the block endpoint. The monitor records the
current target, initially the starting coordinates. For coordinate
$c$ the predicates $e_c\geq-\kappa_c$ and $e_c\leq\kappa_c$ define a
band of half-width $\kappa_c>0$ about that target. Both predicates
must hold at the verified boundary. With scale $\varsigma_c>0$ we
assign the degrees
\begin{equation}\label{eq:study-fuzzy-mixture}
 \xi_c=\frac{e_c}{\sqrt{2}\,\varsigma_c},\qquad
 (p_c^-,p_c^0,p_c^+)
   =\bigl(\max(-\xi_c,0),\,1-|\xi_c|,\,\max(\xi_c,0)\bigr),
 \quad |\xi_c|<1,
\end{equation}
to the categories below, within and above the band. They vary even
inside the band. Thus the middle category has full weight only at the
target. We use the exact inequalities to decide acceptance.

For the construction in Section~\ref{sec:fuzzy-mixture}, take the two
memberships to be $v_1=1-p_c^-$ and $v_2=1-p_c^+$. The product
rule~\eqref{eq:state-activation} assigns weights
$p_c^-,p_c^0,p_c^+,0$ to the truth pairs $(0,1),(1,1),(1,0),(0,0)$,
respectively, since $p_c^-p_c^+=0$. Take all other memberships to
be the observed Boolean values. The matrix $\mathsf M_a$ extracts the
categorical marginals and omits pending event flags. Assigning the
impossible pair $(0,0)$ to the middle category completes the partition
without changing its marginal. This factorization avoids enumerating
the product space.

Write $p_c=(p_c^-,p_c^0,p_c^+)^\top$ and $p^\circ=(0,1,0)^\top$.
The target $\mathsf M_a e_{s^d}$ concatenates one copy of $p^\circ$
per coordinate. Since the two nonzero differences in
$p_c-p^\circ$ for $e_c\ne 0$ have magnitude $|\xi_c|$,
\begin{equation}\label{eq:study-mixture-loss}
 \mathcal L_j=\frac12\sum_{c=1}^{n_p}\|p_c-p^\circ\|^2
   =\sum_{c=1}^{n_p}\frac{e_c^2}{2\varsigma_c^2},
 \qquad
 \frac{\partial\mathcal L_j}{\partial e_c}
   =\frac{e_c}{\varsigma_c^2}.
\end{equation}
At zero error both membership branches give the same derivative of
the loss. With common scale $\varsigma$ the update reduces to
$\psi_{j+1}=\psi_j-\alpha_a S_{\rm nom}^\top e/\varsigma^2$.
With common half-width $\kappa$, the loss test
$\mathcal L_j\leq\kappa^2/(2\varsigma^2)$ is equivalent to
$\|e\|_2\leq\kappa$ and implies $\|e\|_\infty\leq\kappa$.
We check the appropriate norm directly, together with any required
velocities and logical preconditions. Equality at a tolerance boundary can give zero
robustness. We use exact closed guards and the direct certificate
in Appendix~\ref{app:bounds}. The instantaneous event that follows
acceptance leaves the controlled coordinates unchanged.

Equation~\eqref{eq:study-mixture-loss} also limits what we can
conclude from the comparison. In these studies, applying the same
sensitivity update directly to a weighted sum of squared coordinate
errors gives identical controls. The completion counts therefore
measure the effect of correcting the reference. They cannot establish
an advantage for the fuzzy representation over direct error feedback.

\paragraph{Separating the three errors.}
In addition to perturbing the dynamics and bias $b_a^{\rm wm}$,
we vary the planning costs. We fix signed edge weights
$d_{sa}\in[-1,1]$ and add $\eps d_{sa}$ to $c(s,a)$, with
$\eps\geq0$ and clipping at zero only in the satellite study.
At each setting we execute every admitted plan with correction and
compute the following maxima over the resulting action histories
\[
 E_c=\max|\widehat c-c|\leq\eps,\qquad
 \beta=\max|C-c|,\qquad
 \delta_R=\max|\widehat c-C|\leq E_c+\beta.
\]
The setting $\eps=0$ restores the reference table but can leave
a discrepancy $\beta$ between reference and executed costs.
In a separate comparison we eliminate this discrepancy by indexing
each edge by its entire preceding action sequence and setting
$\widehat c=c=C$.

For each controller we measure a completed mission's physical cost
gap relative to the least expensive successful forced plan with the
same initial state, control law, correction memory and stopping rule.
We charge every block. For the tables we count gaps of at most
$10^{-9}$ as zero. The $10^{-10}$ cutoff in the raw arm records
gives the same classifications.
When some plans fail under MPC alone, the uniform execution
hypothesis of Theorem~\ref{thm:main} does not hold for that
controller on the full library. We record
failures and their incurred costs separately.

\subsection{Agile satellite observation and downlink}
A satellite starts at the ground-station pointing direction $G=(0,0)$
with empty memory. It must deliver two images $P_0,P_1$ and may
acquire $O_2,O_3,O_4$ (Figure~\ref{fig:lab-structure}). A capture
requires arrival at the target and a free slot. Each image can be
captured once. A downlink at $G$ delivers all stored images and clears
memory. It is permitted only with nonempty memory. Once both slots are occupied, downlink
is the only permitted next action. The planner records captured,
onboard and delivered sets, the last waypoint, and the remaining
budget. The initial budget $B=11$ covers all captures, a separate
downlink for each, and a final \textsf{Finish} action.

The action \textsf{Finish} requires arrival at $G$, empty memory and delivery of both
mandatory images. It sets $\mathsf{Finished}$ without requiring a
further pointing sample. With $\mathsf{Priority}$ identifying mandatory
images and $\mathsf{Delivered}$ recording downlinks, the goal is
\[
 \mathsf{Finished}\wedge\forall i\,
 [\mathsf{Priority}(i)\Rightarrow\mathsf{Delivered}(i)],
\]
where $i$ ranges over the five images. The separate completion flag allows the planner to postpone \textsf{Finish} and obtain optional images after both mandatory deliveries. We charge accumulated
pointing-path length, $0.12$ per capture, $0.20$ per downlink, and
the utility of each undelivered optional image at \textsf{Finish}.
The base utilities in index order are $(1.6,0.7,1.2)$. Reference
costs replace actual travel by straight-line waypoint distances.
The model uses fixed pointing targets and omits orbital dynamics
and visibility windows.

The pointing state $q^{\rm pos}\in\R^2$ evolves according to
\[
 (q^{\rm pos})^+=q^{\rm pos}+0.2g u+0.2w,\qquad
 w=(g-1)(0.04,-0.08/3)^\top,
\]
where $+$ denotes the next sample, $g$ is the control gain,
$u\in\R^2$ the input, and $w$ a constant drift. The sample period
is $0.2$. MPC predicts $g=1,w=0$ over eight samples with state and
terminal weights $I_2$ and input weight $0.1I_2$. Each block has
five samples. We take $Y(y_j)=q^{\rm pos}$ at the endpoint,
$\varsigma=4$, $\alpha_a=12$, and require $|e_c|<2$ for the fuzzy
map. The acceptance test is $\|e\|_2\leq0.01$, with $\kappa_c=0.01$ in the predicates. The input must satisfy $\|u\|_2\leq10$.

We cross $g\in\{0.85,1,1.15\}$ with $b\in\{-0.08,0,0.08\}$ and
$\eps\in\{0,0.25,0.60\}$. The actions indexed by $a=0,\ldots,6$
correspond, in order, to $P_0,P_1,O_2,O_3,O_4,G$ and \textsf{Finish}.
For a slew the bias is
$b_a^{\rm wm}=b(\cos(0.6+0.71a),\sin(0.6+0.71a))^\top$.
Setting $b=0$ removes it, while $g=1$ removes both gain error and
drift. On $\|u\|_2\leq10$ the largest one-step prediction error
is $0.2(10|g-1|+\|w\|_2)$, attained by aligning $(g-1)u$ with $w$.
Let $C_{\rm mask}$ and $M_{\rm mask}$ be the integers with bit $i$
set for each captured and onboard image $i$, respectively. We use
\[
 d_{sa}=\frac{\big[(11(a+2)+3C_{\rm mask}+7M_{\rm mask})\bmod 17\big]-8}{8},
 \qquad \widehat c=\max\{0,c+\eps d_{sa}\}.
\]

The library contains $1{,}378$ routes. Throughout the grid the
corrected policy combines each mandatory image with a nearby optional
image on the same trip. Setting the estimated charge for missed
images to zero at $\eps=0$ also gives nine completions with correction,
but the planner then collects no optional images. In a separate test
with nominal dynamics, no bias and $\eps=0$, utilities
$(0.2,0.1,0.15)$ favor a single trip for the mandatory images.
With utilities $(1.6,3.0,1.2)$ the isolated target $O_3$ merits
a third trip.

\subsection{Robotic preparation and irreversible processing}
Both robotic studies use a two-joint arm with a scalar conditioning
temperature $T$. The arm starts at rest at $(0,0)$ with $T=0.30$.
For joint $r\in\{1,2\}$ write $x_r=(q_r,v_r)^\top$ for position and
velocity, $u_r$ for the input, and $P$ for the heat-source input.
With sample period $h=0.12$ the nominal dynamics are
\[
 x_r^+=Ax_r+B_u u_r,\quad
 A=\begin{bmatrix}1&h\\0&0.88\end{bmatrix},\quad
 B_u=\begin{bmatrix}h^2/2\\h\end{bmatrix},\qquad
 T^+=0.92T+0.08P .
\]
MPC tracks the reference positions at zero speed over 12 samples.
The joint state, input and terminal weights are
$\operatorname{diag}(3,0.25)$, $0.12$ and $\operatorname{diag}(8,1)$.
The respective temperature weights are $1,3,2$, with the input
penalized relative to its equilibrium value.

The plant parameter $\lambda_p$ changes joint damping, input gains,
offsets, and the process coefficients given below. Let $A_r$ replace
the lower-right entry of $A$ by $0.88+\lambda_p d_r$. With
$d=(0.012,-0.010)$, $f=(0.12,-0.10)$ and
$a^{\rm bias}=(0.018,-0.014)$, the simulation uses
\begin{align*}
 x_r^+&=A_rx_r+(1+\lambda_p f_r)B_u u_r+\lambda_p B_u a^{\rm bias}_r,\\
 T^+&=(0.92+0.004\lambda_p)T+0.08(1-0.06\lambda_p)P+0.001\lambda_p .
\end{align*}
The execution limits are $|q_r|,|v_r|\leq2.5$, $|u_r|\leq12$,
$T\in[0,1.4]$ and $P\in[0,2.5]$. The largest one-sample coordinate
error on this box occurs in the first velocity component and equals
$[0.012(2.5)+0.12(0.12\cdot12+0.018)]|\lambda_p|
=0.20496|\lambda_p|$.
Independently, $\lambda_w$ multiplies fixed action-specific reference
biases of magnitude at most $0.028$ for each joint and $0.025$ for
temperature. Setting either parameter to zero removes the respective
perturbation.

A preparation block comprises 40 samples, with
$Y(y_j)=(q_1,q_2,T)^\top$ at its endpoint, $\varsigma=2$,
$\alpha_a=3$, and $|e_c|<1$ on the checked region. The guard requires
$\|e\|_\infty\leq0.004$, $|v_r|\leq0.015$ for each joint, and all
logical preconditions. We take $\kappa_c=0.004$. During preparation
the arm consumes time and effort but delivers no material. A print
or dose action changes the process variable $p$ only through an
instantaneous irreversible pulse after acceptance. This separates
the effect of order from changes due to continued heating, contact
or flow during preparation.

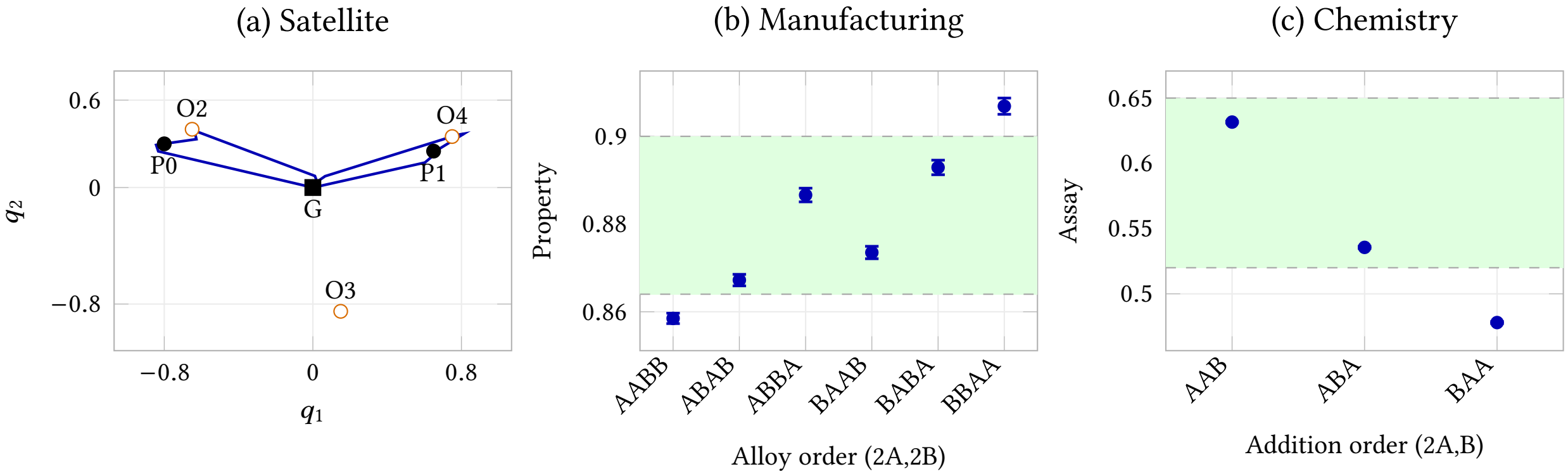
\begin{figure}[tb]
\centering
% Generated by C++ from actual trajectory and supplied deterministic order enclosures.
% Requires pgfplots and \usepgfplotslibrary{groupplots}.
\begin{tikzpicture}
\begin{groupplot}[
 group style={group size=3 by 1,horizontal sep=0.08\linewidth},
 width=0.342\linewidth,height=4.5cm,
 tick label style={font=\scriptsize},label style={font=\scriptsize},
 title style={font=\small},grid=major,grid style={gray!15},
 axis line style={gray!60},tick style={gray!60},
 scaled ticks=false]
\nextgroupplot[title={(a) Satellite},xlabel={$q_1$},ylabel={$q_2$},
 xmin=-1.07,xmax=1.07,ymin=-1.12,ymax=0.8,
 xtick={-0.8,0,0.8},ytick={-0.8,0,0.6}]
\addplot[blue!70!black,thick,no marks] table[x=x,y=y] {satellite_trajectory.dat};
\addplot[only marks,mark=*,mark size=2pt,draw=black,fill=black] coordinates {(-0.8,0.3)};
\node[font=\scriptsize,anchor=north,inner sep=3.5pt] at (axis cs:-0.8,0.3) {P0};
\addplot[only marks,mark=*,mark size=2pt,draw=black,fill=black] coordinates {(0.65,0.25)};
\node[font=\scriptsize,anchor=north,inner sep=3.5pt] at (axis cs:0.65,0.25) {P1};
\addplot[only marks,mark=*,mark size=2pt,draw=orange!85!black,fill=white] coordinates {(-0.65,0.4)};
\node[font=\scriptsize,anchor=south,inner sep=3.5pt] at (axis cs:-0.65,0.4) {O2};
\addplot[only marks,mark=*,mark size=2pt,draw=orange!85!black,fill=white] coordinates {(0.15,-0.85)};
\node[font=\scriptsize,anchor=south,inner sep=3.5pt] at (axis cs:0.15,-0.85) {O3};
\addplot[only marks,mark=*,mark size=2pt,draw=orange!85!black,fill=white] coordinates {(0.75,0.35)};
\node[font=\scriptsize,anchor=south,inner sep=3.5pt] at (axis cs:0.75,0.35) {O4};
\addplot[only marks,mark=square*,mark size=2.3pt,draw=black,fill=black] coordinates {(0,0)};
\node[font=\scriptsize,anchor=north,inner sep=3.5pt] at (axis cs:0,0) {G};
\nextgroupplot[title={(b) Manufacturing},xlabel={Alloy order (2A,2B)},ylabel={Property},
 xmin=0.5,xmax=6.5,ymin=0.85113081597804,ymax=0.91489963001496,
 xtick={1,2,3,4,5,6},xticklabels={AABB,ABAB,ABBA,BAAB,BABA,BBAA},x tick label style={rotate=45,anchor=east,font=\scriptsize},
 y tick label style={/pgf/number format/fixed,/pgf/number format/precision=3,font=\scriptsize}]
\path[fill=green!12] (axis cs:0.5,0.864) rectangle (axis cs:6.5,0.9);
\addplot[gray!70,dashed,no marks] coordinates {(0.5,0.864) (6.5,0.864)};
\addplot[gray!70,dashed,no marks] coordinates {(0.5,0.9) (6.5,0.9)};
\addplot[only marks,blue!70!black,mark=*,mark size=1.8pt,error bars/.cd,y dir=both,y explicit,error bar style={line width=0.8pt},error mark options={rotate=90,mark size=2pt,line width=0.8pt}]
 table[x=index,y=center,y error minus=minus,y error plus=plus] {manufacturing_orders.dat};
\nextgroupplot[title={(c) Chemistry},xlabel={Addition order (2A,B)},ylabel={Assay},
 xmin=0.5,xmax=3.5,ymin=0.4564681730304,ymax=0.6707355528896,
 xtick={1,2,3},xticklabels={AAB,ABA,BAA},x tick label style={rotate=45,anchor=east,font=\scriptsize},
 y tick label style={/pgf/number format/fixed,/pgf/number format/precision=3,font=\scriptsize}]
\path[fill=green!12] (axis cs:0.5,0.52) rectangle (axis cs:3.5,0.65);
\addplot[gray!70,dashed,no marks] coordinates {(0.5,0.52) (3.5,0.52)};
\addplot[gray!70,dashed,no marks] coordinates {(0.5,0.65) (3.5,0.65)};
\addplot[only marks,blue!70!black,mark=*,mark size=1.8pt,error bars/.cd,y dir=both,y explicit,error bar style={line width=0.8pt},error mark options={rotate=90,mark size=2pt,line width=0.8pt}]
 table[x=index,y=center,y error minus=minus,y error plus=plus] {chemistry_orders.dat};
\end{groupplot}
\end{tikzpicture}%
\caption{A corrected pointing trajectory at $(g,b)=(0.85,-0.08)$
and $\eps=0$ visits the two mandatory targets and the nearby optional
targets, returning to $G$ after each pair. For the arm, points give
nominal process values and bars enclose the effects of coefficient and
temperature errors. An order is admitted when the whole bar lies in
the shaded goal interval.}
\Description{The pointing path visits P0 with O2 and P1 with O4. Four
of six alloy orders and two of three reagent orders lie within their
respective goal bands.}
\label{fig:lab-structure}
\end{figure}

\paragraph{Alloy deposition.}
The arm prints four layers using two units each of alloys A and B,
then inspects the part. At layer $i=0,\ldots,3$, the joint targets are
$(-0.48+0.27i,-0.38)$ for A and $(-0.48+0.27i,0.38)$ for B, with
respective temperature targets $T_A=0.60$ and $T_B=0.95$.
The dimensionless material index starts at $p=0$ and changes as
\[
 p^+=\begin{cases}
 (0.72+0.001\lambda_p)p+0.30+0.02(T-T_A),&\text{A},\\
 (0.45-0.001\lambda_p)p+0.52+0.02(T-T_B),&\text{B}.
 \end{cases}
\]
The goal requires use of the full inventory, inspection, and measured
$p\in[0.864,0.900]$. Because the two affine updates do not commute,
the same inventory can leave the part on either side of the acceptable
interval (Figure~\ref{fig:lab-structure}).

To decide which orders to admit, suppose $0\leq l\leq p\leq u$
before a pulse with nominal update $p\mapsto a_0p+b_0$. For
$|\lambda_p|\leq1$ and an accepted temperature error, the next index
lies in
\[
 [(a_0-0.001)l+b_0-0.02(0.004),\,
  (a_0+0.001)u+b_0+0.02(0.004)].
\]
This follows from positivity of the slopes and the temperature
guard. Starting with $[0,0]$, we retain orders whose entire final
interval lies in the goal band. ABAB, ABBA, BAAB and BABA pass this
test. AABB falls below the band and BBAA exceeds it. The action
budget is five.

\paragraph{Automated chemistry.}
The arm picks and doses two units of an abstract reagent A and one
of B. The assay variable starts at $p=0$ and obeys
\[
 p^+=\begin{cases}
 (0.60+0.001\lambda_p)p+0.22+0.02(T-0.50),&\text{A},\\
 (0.80-0.001\lambda_p)p+0.35+0.02(T-0.80),&\text{B}.
 \end{cases}
\]
For the assay interval $[0.520,0.650]$ the same recursion admits
AAB and ABA and excludes BAA. A dose leaves residue $0.03$. Before
changing reagents the arm must wash the tool, multiplying residue by
$0.05$ and bringing it below the limit $0.005$. After the last dose
the arm must mix, wash, transfer, assay, and return home. Thus ABA
requires an extra wash and uses the full budget of 13 actions. The
goal checks the measured assay, dose counts, operation flags, clean
and empty tool, and home pose and speed.

\paragraph{Order selection and costs.}
The planning state retains the full action prefix. Only prefixes
of the admitted programs are allowed, so the planner can always
complete an accepted prefix within budget. For each
operation the reference table charges the distance between consecutive
joint targets, $0.40$ times the absolute temperature setpoint change,
a fixed $0.65$, and a charge that depends on the operation. The physical cost
uses the sampled joint-space path length, the sums of $h\|u\|_2^2$
and $hP^2$ weighted by $0.03$ and $0.04$, elapsed model time weighted by
$0.10$, and the same operation-specific charges. Here $u=(u_1,u_2)^\top$. Each print or dose
adds $0.35$ or $0.05$, respectively, to the heat effort before weighting.
These normalized costs charge every preparation block, so two orders
requiring the same number of operations can differ in cost even when
their nominal travel is similar.

A fixed hash of the action prefix and the next action determines
$d_{sa}$ in $\widehat c=c+\eps d_{sa}$. A second hash of the action
and coordinate determines the reference bias. Appendix~\ref{app:parameters}
specifies the signed weights, biases, setpoints and charges used
by \texttt{cost\_perturbation}, \texttt{world\_bias} and
\texttt{make\_plan} in the C++ implementation. We vary $\lambda_p$ and $\lambda_w$
independently over
$\{0,\pm0.1,\pm0.25,\pm0.5,\pm0.75,\pm1\}$ at each
$\eps\in\{0,0.15,0.40,0.80,1.60\}$. This design allows us to examine
what is missed when both execution errors vary together along
$\lambda_p=\lambda_w$.

\FloatBarrier
\subsection{Completion under independent perturbations}
\label{sec:completion-experiments}

Removing the bias does not in general supply MPC with the right
reference. To quantify the distinction, let $D_f$ be the maximum
one-step preparation error on the stated input and state limits,
and $D_b$ the largest imposed reference bias in norm. Let $S_*$
denote the true nonsingular diagonal sensitivity of $Y(y_j)$ to
$\vartheta_j$. By affinity, the initial reference minus the reference
that would hit the target exactly is $S_*^{-1}e$ on block zero.
We denote its largest norm over the selected corrected missions by
$D_W$, using the Euclidean norm for pointing and the maximum norm
for the arm throughout these three diagnostics.
As Table~\ref{tab:mismatch} shows, each study has residual reference
error at zero bias when the plant differs from the model. The error
vanishes under nominal dynamics and zero bias.

\begin{table}[htbp]
\centering\small\setlength{\tabcolsep}{4.6pt}
\caption{Separate maxima over each grid. $D_f$ and $D_b$ measure
prediction error and imposed bias. $D_W$ measures the initial reference
error on selected missions with correction, also shown for zero bias.
The last three columns compare estimated, reference and executed costs
over all forced plans with correction.}
\label{tab:mismatch}
\begin{tabular}{lrrrrrrr}
\toprule
Study & $D_f$ & $D_b$ & $D_W$ & $D_W$ at $D_b=0$ & $E_c$ & $\beta$ & $\delta_R$ \\
\midrule
Satellite & 0.30144 & 0.08000 & 0.11721 & 0.03704 & 0.60000 & 0.23658 & 0.82909 \\
Manufacturing & 0.20496 & 0.02333 & 0.02815 & 0.01057 & 1.28938 & 1.38127 & 2.61599 \\
Chemistry & 0.20496 & 0.02762 & 0.03497 & 0.01243 & 1.57086 & 1.23650 & 2.64929 \\
\bottomrule
\end{tabular}
\end{table}

\begin{table}[htbp]
\centering\small\setlength{\tabcolsep}{6pt}
\caption{Missions reaching the goal at $\eps=0$, grouped by the
execution errors present. The column headings give the per-action
block limit, including the first block. The final column counts
corrected missions attaining the physical minimum at the standard
limit of 20. Each count is out of the $n$ settings in its row.}
\label{tab:lab-completion}
\begin{tabular}{llrcrrrrc}
\toprule
 & & & \multicolumn{1}{c}{MPC only} & \multicolumn{4}{c}{Corrected} & \\
\cmidrule(lr){4-4}\cmidrule(lr){5-8}
Study & Mismatch & $n$ & 20 & \phantom{0}1 & \phantom{0}2 & \phantom{0}3 & \phantom{0}4 & Optimal \\
\midrule
Satellite & Neither & 1 & 1 & 1 & 1 & 1 & 1 & 1 \\
 & Plant only & 2 & 2 & 0 & 0 & 2 & 2 & 0 \\
 & Bias only & 2 & 0 & 0 & 0 & 2 & 2 & 0 \\
 & Both & 4 & 0 & 0 & 0 & 0 & 4 & 0 \\
\addlinespace[3pt]
Manufacturing & Neither & 1 & 1 & 1 & 1 & 1 & 1 & 1 \\
 & Plant only & 10 & 5 & 4 & 10 & 10 & 10 & 10 \\
 & Bias only & 10 & 2 & 2 & 6 & 10 & 10 & 4 \\
 & Both & 100 & 10 & 9 & 59 & 100 & 100 & 61 \\
\addlinespace[3pt]
Chemistry & Neither & 1 & 1 & 1 & 1 & 1 & 1 & 1 \\
 & Plant only & 10 & 4 & 4 & 10 & 10 & 10 & 10 \\
 & Bias only & 10 & 2 & 2 & 6 & 10 & 10 & 10 \\
 & Both & 100 & 4 & 4 & 45 & 100 & 100 & 100 \\
\bottomrule
\end{tabular}
\end{table}

Sensitivity feedback completes all $1{,}237$ missions across the
three grids. MPC alone completes $158$ with the same limit of 20
blocks per action. These counts include repeated physical settings
at different cost perturbations. Table~\ref{tab:lab-completion}
isolates the execution errors by fixing $\eps=0$. MPC alone completes
both pointing missions with plant error alone, whereas either
nonzero bias prevents completion even with exact dynamics. For each
arm task, either source of error alone can cause failure.

For a successful run the minimum common block limit is the largest
number of blocks used by any one action. Reducing this limit leaves
the deterministic trajectory unchanged up to the first action
requiring more blocks, at which point the run aborts. The counts
for smaller limits therefore follow directly from the traces.
Three blocks per arm action and four per slew suffice with correction.
Appendix~\ref{app:bounds} establishes these bounds over the continuous
parameter ranges, beyond the sampled settings.

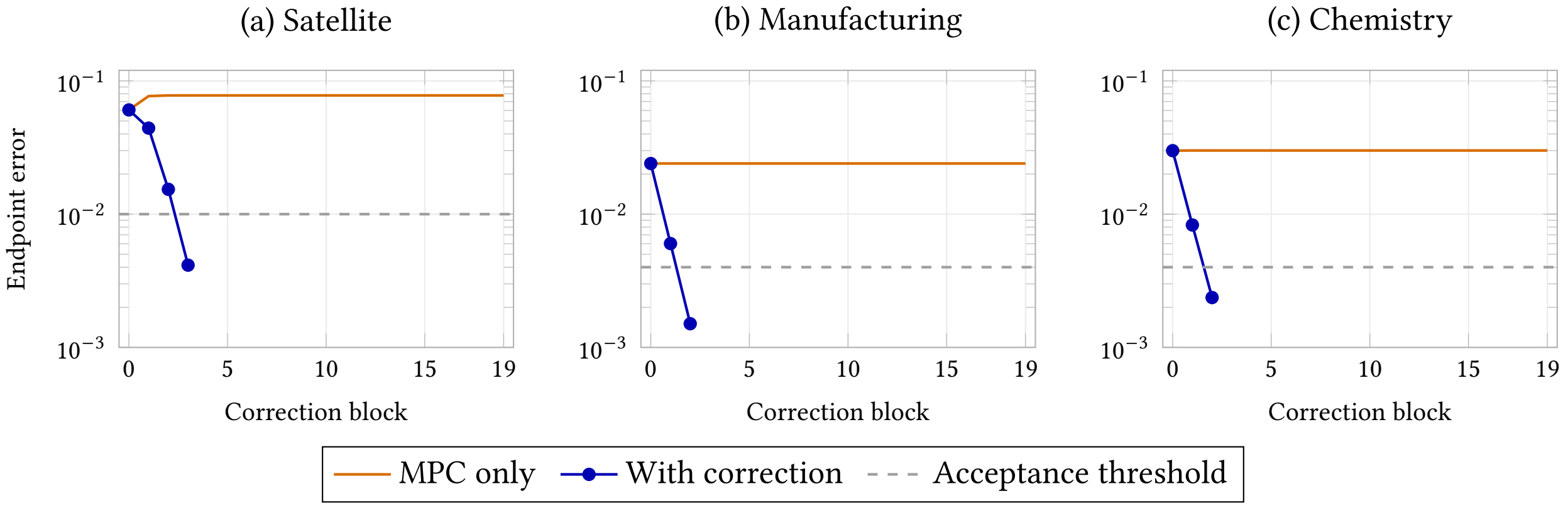
\begin{figure}[tb]
\centering
% First action only, zero planning-cost error; no extrapolation after acceptance.
\begin{tikzpicture}
\begin{groupplot}[
 group style={group size=3 by 1,horizontal sep=0.08\linewidth},
 width=0.342\linewidth,height=4.5cm,
 tick label style={font=\scriptsize},label style={font=\scriptsize},
 title style={font=\small},grid=major,grid style={gray!15},
 axis line style={gray!60},tick style={gray!60},
 xlabel={Correction block},ymode=log,ymin=0.001,ymax=0.12,
 xmin=-0.5,xmax=19.5,xtick={0,5,10,15,19},ytick={0.001,0.01,0.1}]
\nextgroupplot[title={(a) Satellite},ylabel={Endpoint error},legend to name=labfeedbacklegend,legend columns=3,legend style={font=\small,/tikz/every even column/.append style={column sep=5pt}}]
\addplot[orange!85!black,thick,no marks] table[x=block,y=error] {satellite_nominal_feedback.dat};
\addlegendentry{MPC only}
\addplot[blue!70!black,thick,mark=*,mark size=1.6pt] table[x=block,y=error] {satellite_corrected_feedback.dat};
\addlegendentry{With correction}
\addplot[gray!75,dashed,thick,no marks] coordinates {(-0.5,0.01) (19.5,0.01)};
\addlegendentry{Acceptance threshold}
\nextgroupplot[title={(b) Manufacturing}]
\addplot[orange!85!black,thick,no marks] table[x=block,y=error] {manufacturing_nominal_feedback.dat};
\addplot[blue!70!black,thick,mark=*,mark size=1.6pt] table[x=block,y=error] {manufacturing_corrected_feedback.dat};
\addplot[gray!75,dashed,thick,no marks] coordinates {(-0.5,0.004) (19.5,0.004)};
\nextgroupplot[title={(c) Chemistry}]
\addplot[orange!85!black,thick,no marks] table[x=block,y=error] {chemistry_nominal_feedback.dat};
\addplot[blue!70!black,thick,mark=*,mark size=1.6pt] table[x=block,y=error] {chemistry_corrected_feedback.dat};
\addplot[gray!75,dashed,thick,no marks] coordinates {(-0.5,0.004) (19.5,0.004)};
\end{groupplot}
\end{tikzpicture}
\par\smallskip
\pgfplotslegendfromname{labfeedbacklegend}%
\caption{First action at $\eps=0$ for $(g,b)=(0.85,-0.08)$ and
$(\lambda_p,\lambda_w)=(-1,-1)$. The curves show Euclidean pointing
error or maximum position and temperature error for the arm. Block
zero precedes correction. Dashed lines indicate the respective
tolerances. The corrected curves stop on acceptance. The arm also
has a separate speed test.}
\Description{In each task the corrected error falls below the
threshold within a few blocks, while the uncorrected error remains
above it through the final retry.}
\label{fig:lab-feedback}
\end{figure}

\paragraph{Why retries can fail.}
With exact dynamics and $\psi_j=0$, substitution of the nominal
inverse gives $e=S_{\rm nom} b_a^{\rm wm}$ at every block, independently
of its starting state. Repeatedly measuring that state leaves the
bias untouched. For pointing, the exact uncorrected cutoff is
$|b|\leq0.01/[S_{\rm nom}]_{11}$, where $[S_{\rm nom}]_{11}$ denotes the first diagonal
entry of $S_{\rm nom}$. For an arm program $\mathcal P$ at $\lambda_p=0$
the corresponding test is
\[
 |\lambda_w|\max_{a\in\mathcal P,\,c}
     |[S_{\rm nom}]_{cc} b^{\rm wm}_{a,c}(1)|\leq0.004,
\]
where $b^{\rm wm}_{a,c}(1)$ is the bias at $\lambda_w=1$.
The independent speed bound in Appendix~\ref{app:bounds} covers
the remaining continuous guard. Figure~\ref{fig:lab-feedback}
illustrates how the two controllers respond when both sources
of error are present.

\paragraph{Relation to the correction bound.}
Exact measurements give $\delta_{r,a}=0$. On either linear branch
of each coordinate in~\eqref{eq:study-fuzzy-mixture}, the derivative
columns of the categorical marginals have disjoint supports and
norm $1/\varsigma$. Using the same branch for both Jacobians at
zero error gives $\|\widehat J_j-J_j\|=\|S_*-S_{\rm nom}\|/\varsigma$
in the induced Euclidean norm. For nominal dynamics both this error
and the change of loss due to the starting state vanish. With plant
mismatch, the largest observed increase in loss due to the change
of starting state on the corrected pointing trees is about
$1.31\times10^{-4}$. This exceeds the arrival loss threshold
$0.01^2/(2\cdot4^2)=3.125\times10^{-6}$. Even this empirical value
for the uniform context bound would make~\eqref{eq:cap-test}
inconclusive. The direct proof retains the dependence of the next
error on the preceding endpoints.

\FloatBarrier
\subsection{Which completed missions are optimal?}
\label{sec:optimal-experiments}
\begin{table}[tb]
\centering\small\setlength{\tabcolsep}{6pt}
\caption{Plan choice and execution cost. Each row groups perturbations
that select the same plan. Counts and gaps apply separately to each
listed value of $\eps$. All corrected missions finish. The last three
columns compare their costs with the physical minimum. For pointing,
the first trip always visits $P_0,O_2$, so only the second trip is shown.}
\label{tab:lab-cost}
\begin{tabular}{llcrrrr}
\toprule
Study & Tested $\eps$ & Order & \shortstack{MPC only\\completed} &
\shortstack{Corrected\\optimal} & \shortstack{Mean\\gap} & \shortstack{Max.\\gap}\\
\midrule
Satellite & 0 & $P_1, O_4$ & 3/9 & 1/9 & 0.058 & 0.162 \\
 & 0.25, 0.6 & $O_4, P_1$ & 3/9 & 2/9 & 0.053 & 0.168 \\
\addlinespace[3pt]
Manufacturing & 0, 0.15 & ABBA & 18/121 & 76/121 & 0.338 & 2.119 \\
 & 0.4, 0.8, 1.6 & BABA & 18/121 & 0/121 & 0.938 & 1.945 \\
\addlinespace[3pt]
Chemistry & 0, 0.15, 0.4 & AAB & 11/121 & 121/121 & 0.000 & 0.000 \\
 & 0.8, 1.6 & ABA & 13/121 & 0/121 & 2.035 & 3.578 \\
\bottomrule
\end{tabular}
\end{table}

\begin{figure}[tb]
\centering
\input{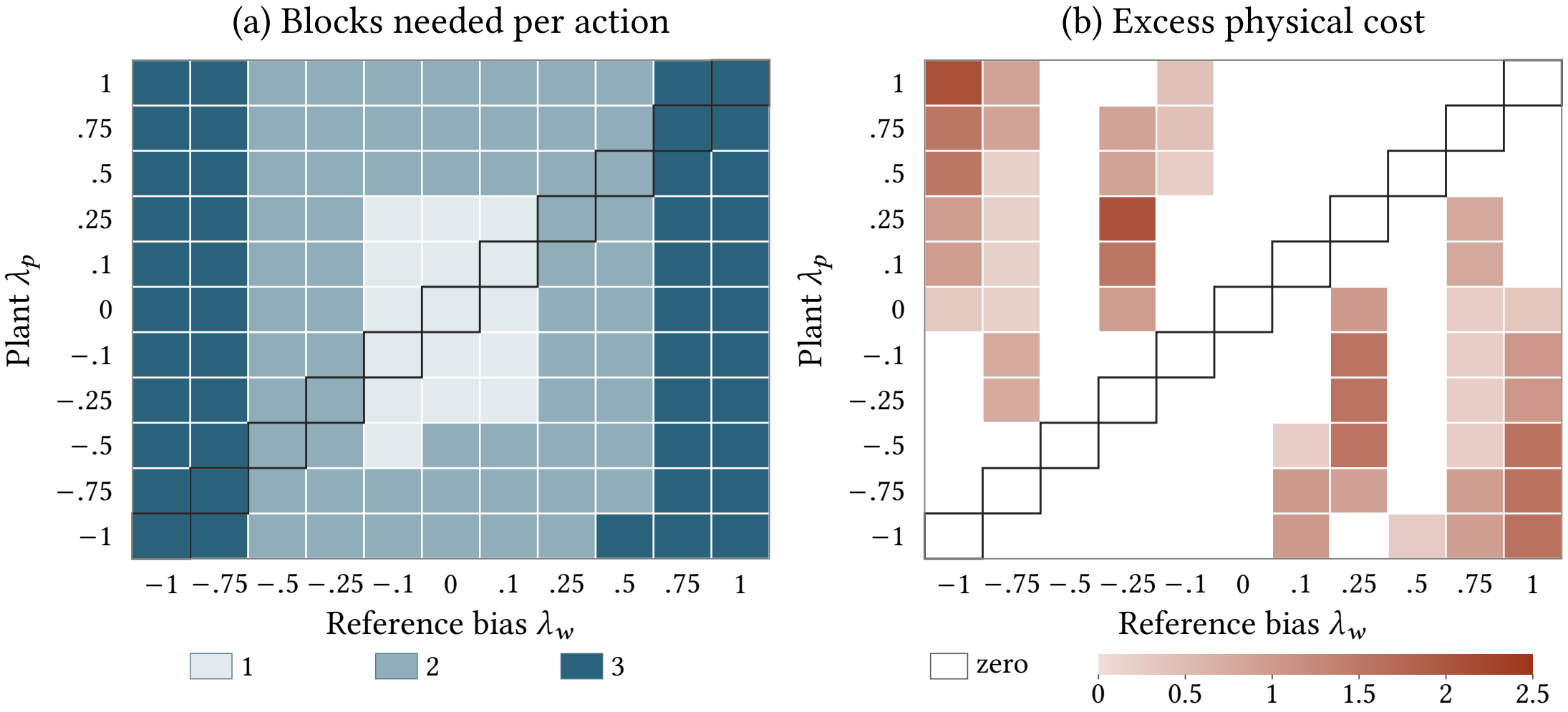}%
\caption{Manufacturing with correction at $\eps=0$. The left panel
gives the smallest per-action block limit for ABBA. The right panel
shows its excess cost over the best executed order. White cells mark
zero gap. Outlined cells have $\lambda_p=\lambda_w$. The parameter
levels are equally spaced for display.}
\Description{Three blocks per action suffice everywhere. All
settings with positive excess cost lie off the diagonal and favor
BAAB over ABBA.}
\label{fig:manufacturing-map}
\end{figure}

At $\eps=0$ the manufacturing planner selects ABBA. It is the
least expensive order to execute with correction at all 11 settings with
$\lambda_p=\lambda_w$. When we vary the two parameters independently,
BAAB costs less at 45 of the 121 settings
(Table~\ref{tab:lab-cost}). Figure~\ref{fig:manufacturing-map}
shows why restricting the experiment to the diagonal would hide
every reversal.

On this grid BAAB beats ABBA precisely when it uses fewer blocks.
For example, at $(\lambda_p,\lambda_w)=(1,-1)$, ABBA uses 15 blocks
and costs $15.630$, whereas BAAB uses 11 blocks and costs $13.511$.
Both pass inspection. The reference table charges once per operation
and misses this difference. Block counts alone do not explain the
chemistry results. AAB saves a wash and remains cheapest throughout
the grid, even at the five settings where it uses more blocks than ABA.

\paragraph{When the cost perturbation changes the plan.}
In manufacturing the reference gap to the nearest competitor, BAAB,
is about $0.53864$. Thus~\eqref{eq:path-gap} guarantees reference
optimality for any edge errors of magnitude below $0.0538$, since
$B=5$. Fixing the perturbation direction gives a sharper threshold.
The estimated cost of an arm plan $P$ is
$J_c(P)+\eps\sum_{(s,a)\in P}d_{sa}$. In manufacturing the slopes
for ABBA, BAAB and BABA are $2.568684$, $0.018318$ and $-1.694916$,
respectively. Applying~\eqref{eq:directional-switch} to all four
orders shows that BABA overtakes ABBA first, at $\eps\simeq0.192$.
In chemistry ABA overtakes AAB at $\eps\simeq0.689$. The lexicographic
rule retains the original order at each exact tie. Both new choices
are physically suboptimal throughout the tested grids. The change in
order leaves completion with correction unaffected.

Pointing illustrates a different effect. Eight routes share the
minimum reference cost. A small positive perturbation changes the
order of two observations on the second trip, breaking the tie
without sacrificing reference optimality. The actual slew lengths
can differ. At $g=1.15,b=0$, for example, visiting $O_4$ before $P_1$
reduces the physical cost gap from $0.01394$ to zero. Accounting for clipping on each
edge, the first tie with a reference-suboptimal route occurs only
at $\eps\simeq1.104$, beyond the tested grid. At the crossing the enumeration rule gives downlink priority
over capture and selects the new route.

\paragraph{Removing the remaining cost error.}
Even at $\lambda_p=\lambda_w=\eps=0$ the arm's distance and setpoint
charges differ from its actual effort and time costs. Merely reducing
$\eps$ cannot guarantee physical optimality across the grid.
By~\eqref{eq:path-gap}, exact search guarantees physical optimality
if $\delta_R$ is strictly less than the smallest positive physical
path gap across the settings divided by $2B$. The smallest gaps
distinguishable at our numerical tolerance are $0.000881$ for
pointing, $0.16211$ for manufacturing and $0.69221$ for chemistry,
to the precision shown. Distinct pointing routes can therefore
have nearly equal costs. These numerical gaps describe the sampled
settings only.

We then use the recorded execution costs as both reference and
estimate on the full prefix tree. The satellite planner solves the
resulting Bellman recursion once and replays the selected route.
The arm planner evaluates the remaining suffixes at each decision.
All 251 replays attain the physical minimum. This comparison requires
advance knowledge of the cost of every prefix and gives no rate
for learning those costs online.

\paragraph{Numerical verification.}
Across 14 checks the Riccati first moves agreed with independently
assembled quadratic programs to within $2.23\times10^{-15}$.
Across 87 checks the endpoint sensitivities agreed with finite
differences to within $1.52\times10^{-10}$. We also compared the
reduced loss and its gradient with explicit categorical calculations.
A separate extended-precision implementation reproduced the completion
outcomes and block counts of all $1{,}452$ forced robotic executions,
with absolute cost differences below $4.1\times10^{-13}$.

\FloatBarrier
\subsection{Discrete repair and continuous correction}
\paragraph{When does changing the next action suffice?}
Consider the route $S\to A\to G$. At $A$ the planner learns that
the edge to $G$ is blocked. Uniform-cost search chooses the detour
through $B$ (cost 2) over the one through $C$ (cost 3). With or
without sensitivity feedback, the same routine executes the leg
to $B$, verifies arrival, replans and reaches $G$. All remaining
actions have accurate implementations, so no correction is needed.

Now let a constant calibration bias $b^{\rm wm}$ enter the reference
map after one successful action. We use the nominal plant dynamics
for pointing and for the laboratory arm. All methods first attempt
the goal with the biased reference. For every destination the
resulting error in the controlled coordinates is
$e=S_{\rm nom}(b^{\rm wm}+\psi)$. With $\psi=0$ changing the
destination cannot change this error. In every timed case with
nonzero bias, the route planner tests the start, the intermediate point
and the goal from the observed state. None passes its guard.
Applying Theorem~\ref{thm:main} after an unexpected change in the
graph or the controller would require a new certificate and a
viable remaining budget.

\paragraph{Adding repair actions.}
We enlarge the vocabulary by actions $\operatorname{Recover}(\psi)$
with fixed offsets on uniform grids. Pointing uses $13$, $49$ or $121$
points per axis in $[-0.12,0.12]^2$, and the arm uses $17$, $41$ or
$81$ in $[-0.04,0.04]^3$. An exact simulator tests candidate labels for
admissibility and arrival from the observed state, which stays fixed
during search. We examine labels in nondecreasing order of
$1+\|\psi\|_2^2$, resolving ties lexicographically. The first feasible
label therefore minimizes this one-step repair cost. The controller
executes it once and verifies the endpoint. Continuous correction
instead updates $\psi$ from each measured endpoint, carrying the
physical state forward through at most 30 further blocks.

\begin{table}[tb]
\centering\small
\caption{Recovery at ordinary tolerances. The calibration cases use
bias $(0.073,-0.061)$ for pointing and $(0.027,-0.023,0.019)$ for
the arm. Labels count available destination or offset choices in the
calibration tests, queries count
simulated candidate executions, and steps count additional physical
samples. Times are medians over nine repetitions after one warm-up
and exclude library construction. Calibration times exclude the common initial
action and goal attempt. The detour timing includes the initial
search and first leg.}
\label{tab:symbolic-recovery}
% Generated from actual C++ runs; times are simulator/algorithm wall times.
\begin{tabular}{llrrrrr}
\toprule
Case & Method & Labels & Queries & Steps & Complete & Time ($\mu$s)\\
\midrule
Blocked edge & Symbolic & 0 & 0 & 10 & yes & 1.7\\
Pointing & Symbolic & 3 & 3 & 0 & no & 0.3\\
Pointing & Fuzzy correction & 0 & 0 & 10 & yes & 0.4\\
Pointing & Discrete repair & 169 & 72 & 5 & yes & 6.9\\
Pointing & Discrete repair & 2401 & 905 & 5 & yes & 87.0\\
Pointing & Discrete repair & 14641 & 5683 & 5 & yes & 569.9\\
Laboratory & Symbolic & 3 & 3 & 0 & no & 1.1\\
Laboratory & Fuzzy correction & 0 & 0 & 80 & yes & 0.9\\
Laboratory & Discrete repair & 4913 & 1433 & 40 & yes & 581.2\\
Laboratory & Discrete repair & 68921 & 22662 & 40 & yes & 8936.1\\
Laboratory & Discrete repair & 531441 & 155994 & 40 & yes & 67671.7\\
\bottomrule
\end{tabular}
\end{table}

At ordinary tolerances every grid admits a repair
(Table~\ref{tab:symbolic-recovery}). A cyclic left shift of each
bias vector gives the same conclusion. With a tenfold tighter tolerance and
a new bias lying between grid points, only the finest grids succeed
(Table~\ref{tab:symbolic-precision}). The cost of discrete search
here comes from testing alternatives at a single symbolic state.
The additional simulation work saves physical trials. A successful
discrete repair uses one additional block. Continuous correction
uses two additional blocks at the ordinary tolerance and four at the
tighter tolerance.

\begin{table}[tb]
\centering\small
\caption{Recovery with tolerances $0.001$ for pointing and $0.0004$
for the arm. The corresponding biases $b^p$ are
$(0.0733,-0.0613)$ and $(0.0273,-0.0232,0.0191)$.
Counts have the same meaning as in Table~\ref{tab:symbolic-recovery}.
Times are in milliseconds.}
\label{tab:symbolic-precision}
% Tenfold tighter endpoint tolerance; same nominal physical models.
\begin{tabular}{llrrrrr}
\toprule
Case & Method & Labels & Queries & Steps & Complete & Time (ms)\\
\midrule
Pointing & Symbolic & 3 & 3 & 0 & no & $<0.001$\\
Pointing & Fuzzy correction & 0 & 0 & 20 & yes & $<0.001$\\
Pointing & Discrete repair & 169 & 169 & 0 & no & 0.016\\
Pointing & Discrete repair & 2401 & 2401 & 0 & no & 0.231\\
Pointing & Discrete repair & 14641 & 7325 & 5 & yes & 0.900\\
Laboratory & Symbolic & 3 & 3 & 0 & no & 0.001\\
Laboratory & Fuzzy correction & 0 & 0 & 160 & yes & 0.002\\
Laboratory & Discrete repair & 4913 & 4913 & 0 & no & 1.874\\
Laboratory & Discrete repair & 68921 & 68921 & 0 & no & 60.771\\
Laboratory & Discrete repair & 531441 & 272698 & 40 & yes & 140.242\\
\bottomrule
\end{tabular}
\end{table}

\paragraph{Separating tolerance from calibration.}
To isolate the effect of the tolerance we repeat both tests at
$b^{\rm wm}=\eta b^p$, with $\eta\in\{1,0.1,0.01,0\}$. Write
$\|\cdot\|_*$ for the Euclidean pointing norm or maximum arm norm.
With the other guards satisfied, the initial block passes exactly
when $\eta\leq\kappa/\|S_{\rm nom} b^p\|_*$ for tolerance $\kappa$.
Substituting the update derived from~\eqref{eq:study-mixture-loss} into
the endpoint error gives, for coordinate $c$ after block $j$,
\[
 e_{j+1,c}=(1-\alpha_a [S_{\rm nom}]_{cc}^2/\varsigma^2)e_{j,c}.
\]
The first predicted crossing agrees with the observed stopping block
in every case, with speed checked independently. Thus scaling the bias
and tolerance down together preserves the number of corrections in
these tests.

At full bias $b^p$ the tighter tolerance leaves exactly one feasible
label on each fine grid. At ordinary tolerance the same fine grids admit 86 labels for
pointing and 512 for the arm. If the feasible set is fixed,
uniform label-cost errors strictly below half the gap from the
minimum to the next distinct feasible cost preserve optimality
by~\eqref{eq:path-gap} with $B=1$. This argument concerns the
one-step repair objective alone.

We timed the single-threaded C++20 implementation on an Intel Xeon
Platinum 8573C under Linux using a monotonic clock. We compiled with
GCC~14.2.0 and \texttt{-O2}. The timings include simulator calls and
evaluation of cached Riccati policies. Physical sample counts
measure the additional motion. The discrete method benefits from an exact simulator
and an ideal hold during search. Indexing or constraint propagation
could reduce the number of queries. In these affine models a known
bias could even be canceled directly by setting $\psi=-b^{\rm wm}$.
The comparison therefore describes the tradeoff for this particular
choice of recovery actions and search procedure.
\FloatBarrier
\section{Related Work}
\label{sec:related}

\paragraph{Planning while acting.}
Limited lookahead raises two familiar questions in real-time heuristic search. Will the agent reach a goal on the current trial, and how good a solution will it eventually learn? \citet[Theorems~7.5--7.7]{bulitko2006learning} establish completeness, convergence and a cost bound for learning real-time search under their assumptions on the heuristic and search procedure. In our setting a trial can fail even if the search selects an edge on a shortest path, since the controller must still realize the edge. We establish progress on a single trial by preserving a feasible continuation within the remaining budget. Our conclusions about successive trials are conditional on bounds for the learned quantities.

There are also two different reasons for a poor decision at a deadline. Search may have found only an approximate minimizer of the current objective, or that objective may be an inaccurate estimate of execution cost. The incumbent and lower bounds maintained by anytime heuristic search \citep{hansen2007anytime} can quantify the first error. Even an exact solution leaves the second error. In Section~\ref{sec:theory} we account for the cost of each action and for the value assigned to the remaining task at the search frontier.

When an observation changes the available actions, earlier search results can help repair a plan. D* Lite reuses search information as the agent discovers changes in the terrain \citep{koenig2002dlite}. In probabilistic planning, FF-Replan solves a deterministic approximation and replans from the state observed after execution \citep{yoon2007ffreplan}. In a changing workspace, \citet{castaman2021receding} combine a task planner with geometric reasoning and motion planning over a receding horizon. The blocked route in Section~\ref{sec:examples} gives a simple example of a change that requires replanning. A persistent calibration error presents a different difficulty. Every available destination may be missed by the same offset, in which case a change of destination alone cannot resolve the error.

\paragraph{Logical effects and continuous motion.}
\citet{fox2006modelling} give a semantics for actions, processes and events in mixed discrete--continuous planning domains using hybrid automata. In the present formulation an action can involve many control decisions before an event takes place. The planner sees a single transition once the event and its consequences have been verified. How to realize an abstract action while preserving the possibility of realizing its successors is central to task and motion planning \citep{garrett2021integrated}. In particular, the serializability condition in \citet{kaelbling2011now} addresses the feasibility of successive refinements. Our initiation sets specify the physical states from which the next refinement is guaranteed to succeed.

Two approaches to sequential manipulation illustrate the role of the interface. \citet{toussaint2022sequence} optimize waypoints, timing and motion online for a given sequence of constraints. \citet{hedegaard2026skill} use geometric descriptions of where heterogeneous skills can start and end to plan motions between them. Here the planner can revise the sequence after each verified action. To justify a revision, we require every endpoint of the preceding action to lie in a set from which the selected continuation is executable. We charge for the full motion needed to reach such an endpoint, including failed attempts at preparation.

\citet{wongpiromsarn2012receding} combine intermediate goals, a receding-horizon trajectory planner and a controller to satisfy a temporal-logic specification. They use simulation relations between levels and consider failures of the modelling assumptions. Approximate relations between discrete and continuous systems are studied more generally by \citet{girard2007approximation}. An alternative is to encode signal temporal logic directly in a mixed-integer MPC problem \citep{raman2014stl}. Here the logical planner retains a finite relational description, including memory for ordered events. We use the minimum and maximum operations of quantitative logical semantics \citep{fainekos2009robustness} to certify the truth of formulas at a measured state. A separate fuzzy representation supplies a loss whose derivative guides preparation before the effect has been established.

\paragraph{Model predictive control and learning.}
Stability, recursive feasibility and disturbance rejection have a substantial literature in MPC \citep{mayne2000constrained,mayne2005robust}. For the present purpose an execution guarantee must also specify when a particular action can stop. Performance over a succession of such actions requires a further comparison. \citet{gruene2008performance} use relaxed dynamic programming inequalities to study the cost of receding-horizon control. We sum a corresponding one-step inequality over the logical decisions up to the first verified goal, charging all the control samples used for each decision.

A model can yield a good policy even when it reproduces the dynamics imperfectly \citep{gros2020data}. In a parameterized controller, the relevant derivative depends on what the controller actually computes. \citet{amos2018differentiable} study differentiation through MPC, and \citet{zanon2020rti} derive sensitivities for an implementation based on real-time iteration. \citet[Secs.~6.5--6.6]{kungurtsev2026mission} used the discrepancy between predicted and observed logical states to update the planning model and the map from actions to MPC parameters. Here we specify a normalized mixture of valuations, allow the correction to use selected marginals, and quantify how errors in the closed-loop derivative and motion between attempts affect the time to readiness.

\section{Conclusions}
\label{sec:conclusions}
A failed action can call for two different responses. If a route is blocked, a different sequence of actions may reach the goal. If every destination is missed by the same offset, changing the route leaves the calibration error in place. In that case the measured endpoint can guide a correction to the controller's reference. For an irreversible action, the planner must still verify the event and its effects before proceeding.

The execution bound allows the starting state to change between attempts. It requires the loss to fall far enough to establish readiness, with separate checks for any conditions omitted from the loss. The planning bound then uses a feasible continuation and a decreasing action budget to establish progress. Its cost comparison distinguishes errors in search and prediction from variation in the cost of realizing the same logical action. The distinction matters even with exact search and complete lookahead.

In manufacturing, varying plant and reference errors together concealed every reversal in the preferred order. Varying them independently revealed how the number of corrections affected execution cost. The exact-cost replays recover the physical optimum using costs recorded for every feasible prefix. An open question is how to obtain comparable guarantees from the much smaller set of prefixes visited online. A second is how to maintain a feasible continuation when observations change which actions are available.
\FloatBarrier
\section*{Acknowledgments}
The author used ChatGPT (OpenAI) to help review and revise the proofs, clarify definitions, check references, and edit the manuscript. ChatGPT also assisted in rerunning the numerical experiments, checking the results, and revising the code that generates the tables and figures. The author takes full responsibility for the content of this article.

\begingroup\small\setlength{\bibsep}{4pt plus 1pt}
\bibliographystyle{plainnat}
\bibliography{references}
\endgroup

\appendix
\section{Completion bounds and model parameters for the three studies}
\label{app:bounds}
We prove completion for the sensitivity feedback controller with the exact measurements and closed guards of Section~\ref{sec:examples}. The proof uses the direct verification option in Theorem~\ref{thm:main}. We hold the plant coefficients and the added bias fixed during each action. Each new block starts at the preceding endpoint without intervening motion. To bound the stopping time, we continue preparation hypothetically even if an earlier endpoint passes the guard. The actual preparation is a prefix of this calculation.

\subsection{A four-block bound for pointing}
For a slew with $0.85\leq g\leq1.15$, drift $w$ as in Section~\ref{sec:examples} and $\|b_a^{\rm wm}\|\leq0.08$, the control is $u=K(\vartheta-q^{\rm pos})$. To evaluate $K$ let $P_0^{\rm Ric}=1$ and, for $i=1,\ldots,8$, set
\[
 K_i=\frac{0.2P_{i-1}^{\rm Ric}}{0.1+0.04P_{i-1}^{\rm Ric}},\qquad
 P_i^{\rm Ric}=1+P_{i-1}^{\rm Ric}-0.2P_{i-1}^{\rm Ric}K_i .
\]
Thus $K=K_8=85570080/36940081$. Put $A_g=(1-0.2gK)^5$ and $S_g=1-A_g$, with $A_1,S_1$ denoting their nominal values. Five applications of the sample dynamics from position $q$ give the endpoint $A_gq+S_g(\vartheta+w/(gK))$.

At a planning boundary take $I_s$ to require the recorded data and location in $s$ and a pointing error of at most $0.01$ at that location. The initial state meets these requirements. Let $e_{-1}$ be the entry position minus the new target $t_a$ and let $e_j=Y(y_j)-t_a$ be the corresponding error after block $j$. The most distant pair of waypoints is $P_0,O_4$, separated by $\sqrt{1.55^2+0.05^2}$. Allowing for the preceding tolerance gives $\|e_{-1}\|<1.57$. Substitute $\vartheta_j=(t_a-A_1q)/S_1+b_a^{\rm wm}+\psi_j$ into the endpoint formula and use~\eqref{eq:study-mixture-loss} to obtain
\begin{align*}
 e_j&=C e_{j-1}+d+S_g\psi_j,&
 C&=(A_g-A_1)/S_1,& d&=S_g\bigl(b_a^{\rm wm}+w/(gK)\bigr),\\
 \psi_{j+1}&=\psi_j-\gamma e_j,&
 \gamma&=12S_1/16,& \psi_0&=0 .
\end{align*}
Subtracting consecutive error equations eliminates the constant bias and gives $e_{j+1}=D e_j-C e_{j-1}$ with $D=1+C-\gamma S_g$. Define $p_{-1}=0$, $p_0=1$ and $p_{j+1}=D p_j-C p_{j-1}$. Since $e_0=Ce_{-1}+d$, substitution at $j=0,1$ and induction give
\[
 e_j=C(p_j-p_{j-1})e_{-1}+p_j d .
\]
The function $A_g$ decreases with $g$ on the given interval and $\|w\|/(gK)<0.004$. Evaluating the endpoints gives $-0.0234<C<0.0391$, $0.275<D<0.382$, $S_g<0.98$ and $\|d\|<0.98(0.08+0.004)=0.08232$. To retain the dependence between $D$ and $C$, put $D_1=1-\gamma S_1\in(0.315,0.316)$. Since $S_g=S_1(1-C)$, we have $D=D_1+(2-D_1)C$. The coefficient $2D_1(2-D_1)-1$ lies between $0.061$ and $0.065$. It follows that
\begin{align*}
 p_2&=D_1^2+[2D_1(2-D_1)-1]C+(2-D_1)^2 C^2\in(0.097,0.107),
 \\
 p_3&=D(p_2-C)\in(0.015,0.050).
\end{align*}
In particular, the lower and upper estimates for $p_2$ follow from
$0.315^2-0.065(0.0234)>0.097$ and
$0.316^2+0.065(0.0391)+1.685^2(0.0391)^2<0.107$.
Using $p_1=D$ and the formula for $e_j$ gives $\|e_0\|<0.146$, $\|e_1\|<0.078$, $\|e_2\|<0.027$, and, if a fourth block is needed,
\[
 \|e_3\|<0.0391(0.107-0.015)1.57+0.050(0.08232)<0.0098.
\]
All four endpoints lie inside the fuzzy region. In particular, the bounds justify each successive use of the quadratic loss. Since $\gamma<0.72$, they give $\|\psi_j\|<0.72(0.146+0.078+0.027)$ for $0\leq j\leq3$. Each block's initial control has norm at most $K(1.57/S_1+0.08+\|\psi_j\|)<4.45$ since $S_1>0.95$. Within a block $u^+=(1-0.2gK)u+0.2gK(-w/g)$. This is a convex combination of two controls of norm below $10$, so induction gives the input bound at every sample.

Each capture adds one previously uncaptured image to a free slot. Each downlink transfers all stored images exactly once and clears the slots. Neither event changes the pointing coordinates. The pointing test thus accepts within four blocks, and the event restores the required data and position conditions for the successor. Some grid cases attain this bound. At most five captures and five downlinks require at most $200$ physical samples in total, excluding deliberation and with instantaneous commits and \textsf{Finish}.

For the bias parameterization in Section~\ref{sec:examples}, $\|b_a^{\rm wm}\|=|b|$. At $g=1$ we have $C=0$, $w=0$ and $\|e_j\|=S_1|b|D_1^j$ with correction. Without correction the error stays at $S_1|b|$. Thus the exact uncorrected bias threshold at this gain is $|b|\leq0.01/S_1\simeq0.01047$. With correction and a cap of $L$ blocks the corresponding test is $S_1|b|D_1^{L-1}\leq0.01$ within the admissible region.

\subsection{A three-block bound for arm preparation}
Consider one channel with scalar target $t$ and scalar tracking reference $\vartheta$. For joint $r$ write $q=q_r$, $v=v_r$ and $u=u_r$, and put $x=(q-t,v)^\top$ and $L=(1,0)$. For conditioning put $x=T-t$ and $L=1$. The error measured for correction is $Lx$. At fixed $\vartheta$ the sample dynamics have the form
\[
 x^+=Fx+H(\vartheta-t)+d .
\]
For each joint let $B_r=(1+\lambda_p f_r)B_u$. The Riccati gain for the first move is $K=(K_q,K_v)\simeq(4.246652,\allowbreak 2.365014)$. The input is $u=-Kx+K_q(\vartheta-t)$, so
\[
 F=A_r-B_rK,\qquad H=B_rK_q,\qquad d=\lambda_p B_u a^{\rm bias}_r .
\]
For the temperature channel put $a_T=0.92+0.004\lambda_p$ and $b_T=0.08(1-0.06\lambda_p)$. The corresponding gain is $k_T\simeq0.135003$. Substituting $P=(1+k_T)\vartheta-k_T T$ and using $a_T+b_T-1=-0.0008\lambda_p$ gives
\[
 F=a_T-b_Tk_T,\qquad H=b_T(1+k_T),\qquad d=(0.001-0.0008t)\lambda_p .
\]
In each case $d=H\delta$ with $\delta=(Ld)/(LH)$. For the joint, $H$ and $d$ are multiples of the same column and $LH>0$. The conditioning channel is scalar with $H>0$.

Set $S_k=\sum_{r=0}^{k-1}F^rH$, including $S_0=0$, and denote nominal coefficients by a bar. Let $s_{\rm nom}=L\bar S_{40}$ be the corresponding diagonal entry of $S_{\rm nom}$ in Section~\ref{sec:examples}. Define the row $R=L\bar F^{40}/s_{\rm nom}$, the scalar $z=b^{\rm wm}+\psi+\delta$ and $\gamma=3s_{\rm nom}/4$, where $b^{\rm wm},\psi$ are the bias and correction in this channel. For a block starting at $x$ the nominal inverse gives $\vartheta-t=-Rx+z-\delta$. The $k$-step response and the next offset are therefore
\[
 x_k=D_kx+S_kz,\qquad D_k=F^k-S_kR,\qquad
 z^+=z-\gamma Lx_{40}=(1-\gamma L S_{40})z-\gamma L D_{40}x .
\]
These equations propagate the pair $(x,z)$ to $(x_{40},z^+)$, retaining the change of starting state. The initial offset uses $\psi=0$.

The interval calculation in \texttt{arm\_certificate.cpp} divides $[-1,1]$
into $1{,}024$ equal closed subintervals for $\lambda_p$ and uses outward
rounding throughout, including the nominal Riccati recursion. It allows arbitrary
constant proposal biases per primitive with magnitudes at most $0.028$
for either joint and $0.025$ for conditioning.
Targets lie in $[-0.72,0.68]$ in either joint and $[0.25,0.95]$ in temperature. These ranges and the preceding acceptance tolerances give
$|q-t|\le1.404$, $|v|\le0.015$ and $|T-t|\le0.704$ at entry, with
$0.246\le T\le0.954$. These bounds also include the initial state.
For each joint we enclose $x_k$ at all 41 block indices and evaluate the control for $0\le k<40$ as
\[
 u_k=(K_q-KS_k)z-(KD_k+K_qR)x-K_q\delta.
\]
For temperature the calculation uses $0<F<1$. At fixed reference, each sample is a convex combination of the current temperature and a fixed equilibrium. The temperature thus stays between the block endpoints. If $\mathcal T_{\rm block}$ encloses these endpoints, the heat input is enclosed by
\[
 (1+k_T)(t-Rx+z-\delta)-k_T\mathcal T_{\rm block}.
\]
The calculation brackets decimal inputs by adjacent binary64 numbers and checks that every divisor is positive. It expands each rounded lower and upper extremum outward by one representable number. Under correctly rounded binary64 arithmetic without reassociation or contraction, induction over the arithmetic operations gives enclosures of the real-arithmetic values. Propagating three blocks gives
$|q-t|<0.00283$, $|v|<0.000048$ and $|T-t|<0.00380$ at the third endpoint.
Throughout, $|q|<2.125$, $|v|<1.45$, $|u|<6.12$, $0.213<T<0.987$
and the heat input lies in $(0.096,1.103)$.
At the first endpoint $|v|<0.00392$ uniformly over the permitted biases. All three endpoints have position and temperature errors below $0.037$, inside the region required for fuzzy feedback. Hence the controller passes the continuous guard within three blocks. A commit leaves the controlled coordinates unchanged, restoring the entry bounds for the next action.

At each prefix the initiation set also requires the corresponding inventory and processing flags, the allowed residue and the property interval from Section~\ref{sec:examples}. These conditions hold initially. Preparation preserves them. Each pulse maps the current property interval into the next because the slopes are positive and the accepted temperature error is at most $0.004$. A wash reduces the residue to at most $0.03(0.05)=0.0015$, below $0.005$. The discrete updates therefore establish the required conditions for the next prefix. Over the admitted orders, the resulting final intervals lie within $[0.8659,0.8946]$ for manufacturing and $[0.5347,0.6324]$ for the laboratory, both inside the respective goal bands.

Thus manufacturing requires at most $5(3)(40)=600$ samples and the laboratory at most $13(3)(40)=1{,}560$ samples. The bounds cover the sampled mathematical models. Deliberation, intersample motion and roundoff in a deployed controller require separate estimates.
\subsection{Parameters for reproducing the studies}
\label{app:parameters}

\paragraph{Pointing.}
In image index order the five targets are
\[
 (-0.80,0.30),\quad (0.65,0.25),\quad (-0.65,0.40),\quad
 (0.15,-0.85),\quad (0.75,0.35).
\]
The downlink target is the origin. The planner considers a downlink
first, then captures in increasing index order, then \textsf{Finish},
skipping inapplicable actions. The priority-only policy ignores the utility penalty when selecting
actions. We still include it in the reported execution cost.

\paragraph{Arm.}
Table~\ref{tab:parameter-values} gives the targets and charges.
The index $j$ in a label starts at one and counts prints or doses
in the order. A pick uses the index of the dose it supplies. A wash
between reagents uses the index of the preceding dose. Thus AAB
starts with \texttt{PickA1}, \texttt{DoseA1}, \texttt{PickA2},
\texttt{DoseA2}, \texttt{Wash2} and \texttt{PickB3}.
Each charge in the final column is incurred once at the verified
operation. The reference cost also includes the fixed $0.65$ per
operation. The physical cost uses the measured time and effort
specified in Section~\ref{sec:examples}.

\begin{table}[htbp]
\centering\small
\caption{Arm targets and operation charges. Here $r_j=-0.48+0.27(j-1)$.
The two wash labels use the same targets and charge.}
\label{tab:parameter-values}
\begin{tabular}{lrrrr}
\toprule
Action label & $q_1$ & $q_2$ & $T$ & Charge\\
\midrule
\texttt{PrintA}$j$ & $r_j$ & $-0.38$ & 0.60 & 0.75\\
\texttt{PrintB}$j$ & $r_j$ & $0.38$ & 0.95 & 0.95\\
\texttt{Inspect} & $0.12$ & $-0.15$ & 0.30 & 0.25\\
\midrule
\texttt{PickA}$j$ & $-0.72$ & $0.32$ & 0.35 & 0.12\\
\texttt{PickB}$j$ & $0.68$ & $0.40$ & 0.35 & 0.12\\
\texttt{DoseA}$j$ & $0.05$ & $0.15$ & 0.50 & 0.18\\
\texttt{DoseB}$j$ & $0.05$ & $0.15$ & 0.80 & 0.18\\
\texttt{Wash}$j$, \texttt{WashFinal} & $-0.65$ & $-0.50$ & 0.25 & 0.30\\
\texttt{Mix} & $0.05$ & $0.15$ & 0.65 & 0.20\\
\texttt{Transfer} & $0.55$ & $-0.35$ & 0.35 & 0.25\\
\texttt{Assay} & $0.25$ & $-0.55$ & 0.40 & 0.25\\
\texttt{Home} & $0$ & $0$ & 0.30 & 0.05\\
\bottomrule
\end{tabular}
\end{table}

\paragraph{Deterministic perturbations.}
For an ASCII string $w$, start at $h_0=1469598103934665603$.
For each byte $w_i$ in order, put
\[
 h_i=1099511628211\,(h_{i-1}\mathbin{\oplus}w_i)\bmod 2^{64},
 \qquad
 D(w)=2\frac{h_{|w|}\bmod 1000001}{1000000}-1 ,
\]
where $\oplus$ is bitwise exclusive OR. For $d_{sa}$ apply $D$ to the
action prefix including the candidate action, placing a slash before
each label and appending \texttt{/cost}. For example, the second edge
of ABBA uses \texttt{/PrintA1/PrintB2/cost}. For the reference bias,
append \texttt{/world/0}, \texttt{/world/1} or \texttt{/world/2} to
the current label alone, with no leading slash. Multiply $D$ of the
resulting string by $\lambda_w$ and by $0.028$, $0.028$ or $0.025$
for $q_1$, $q_2$ or $T$, respectively. The same string always gives
the same perturbation.

\paragraph{Recovery tasks.}
The route example uses $S=(0,0)$, $A=(0.10,-0.08)$,
$B=(0.30,0.15)$, $C=(0.25,-0.25)$ and $G=(0.70,0.25)$.
The directed edges $SA,AG,AB,BG$ each cost one, and $AC,CG$ each
cost $1.5$. The pointing calibration task uses $S,A,G$.
The corresponding arm targets $(q_1,q_2,T)$ are $(0,0,0.30)$,
$(0.10,-0.08,0.45)$ and $(0.24,-0.18,0.60)$. In both tasks the specified
calibration bias takes effect after the intermediate target is reached.
\FloatBarrier
\end{document}